\documentclass{article}
\usepackage{graphicx}

\usepackage{comment}
\usepackage{amsmath,amsthm,amsfonts,amssymb,amscd}
\usepackage{authblk}
\usepackage{geometry}
\usepackage{mathtools}
\usepackage{float}
\usepackage{graphicx}
\usepackage{enumitem}
\usepackage{tikz}
\usepackage[square,sort,comma,numbers]{natbib}
\usepackage{subcaption}
\usepackage{hyperref}
\usepackage{thmtools} 
\usepackage{thm-restate}

\usepackage{mathrsfs}
\hypersetup{
     colorlinks=true,
     linkcolor=blue,
     filecolor=blue,
     citecolor = black,      
     urlcolor=cyan,
     }
\usepackage[T1]{fontenc}
\newtheorem{remark}{Remark}[section]
\newtheorem{theorem}{Theorem}[section]
\newtheorem{proposition}{Proposition}[section]
\newtheorem{corollary}{Corollary}[theorem]
\newtheorem{lemma}{Lemma}[section]

\theoremstyle{definition}

\newtheorem{assumption}{Assumption}[section]

\newcommand{\R}{\mathbb{R}}
\newcommand{\N}{\mathbb{N}}

\newcommand{\Z}{\mathbb{Z}}

\newcommand{\E}{\mathbb{E}}

\newcommand{\lomega}{\overline{\Omega}}

\newcommand{\vc}{\vcentcolon}
\newcommand{\eps}{\varepsilon}
\newcommand{\kk}{k}
\newcommand{\ind}{\mathbf{1}}

\DeclareMathOperator{\Ima}{Im}

\def\X{{\mathcal X}}

\def\L{{\mathcal L}}

\def\L{{\mathcal L}}

\newcommand{\grad}{\mathrm{grad}_\mu^\eps}
\newcommand{\supp}{\mathrm{supp}\ }
\usepackage{amsmath}

\usepackage[capitalise]{cleveref}
\usepackage{todonotes}
\newcommand{\dive}{\mathrm{div}}

\title{On the convergence of the Sinkhorn Riemannian metric for measures with density}
\author{Liane Xu\thanks{Program in Applied and Computational Mathematics, Princeton University}}
\date{\vspace{-7.5ex}}
\begin{document}
\maketitle

\begin{abstract}
   The Sinkhorn divergence is a debiased version of entropy-regularized optimal transport (EOT), originally introduced to make EOT more amenable as a loss function in machine learning.
   This debiasing also allows one to use the Sinkhorn divergence to define a formal Riemannian metric $g^\eps$ for each $\eps > 0$. Despite its parallels with the Wasserstein-2 Riemannian structure, its convergence as $\eps \to 0^+$ is not well-understood, in particular at probability measures $\mu$ with a density with respect to the Lebesgue measure.   
   In this paper, we study the convergence as $\eps \to 0^+$ of $g^\eps$ at a measure $\mu$ with compact support, bounded density and finite Fisher information. 
   We additionally record a few results on a closely related Dirichlet form, which is defined based on the entropic optimal transport plan from $\mu$ to itself.
\end{abstract}
% \tableofcontents

\section{Introduction}
\label{sec:background}

For $\X \subset \R^d$ compact, probability measures $\mu, \nu \in \mathcal{P}(\X)$ and $\eps > 0$, we consider the entropy-regularized optimal transport (EOT) problem given by
\begin{equation}
\label{eq:eot-primal}
    \mathrm{OT}_\eps(\mu, \nu) \vc= \inf_{\pi \in \Pi(\mu, \nu)} \int \|x-y\|^2 d\pi(x, y) + \eps \mathrm{KL}(\pi | \mu \otimes \nu),
\end{equation}
where $\Pi(\mu, \nu)$ denotes the set of couplings between $\mu$ and $\nu$ and $\mathrm{KL}$ denotes the Kullback–Leibler divergence. 
Since (\ref{eq:eot-primal}) can be approximated efficiently with Sinkhorn's algorithm \cite{cuturi2013sinkhorn, sinkhorn1964relationship}, it has become a popular method for approximating the squared Wasserstein-2 distance
\begin{equation}
\label{eq:w-2}
W_2(\mu,\nu)^2 \vc = \inf_{\pi \in \Pi(\mu, \nu)} \int \|x-y\|^2 d\pi(x, y). 
\end{equation}
In addition, EOT exhibits various statistical benefits (e.g., \cite{genevay2019sample, mena2019statistical,rigollet2025sample}) and has rich connections with Schr\"odinger bridges and entropy minimization with respect to a path measure \cite{leonard2013survey, gentil2017analogy}.

However, $\mathrm{OT}_\eps(\mu, \mu)$ is often strictly positive, and minimizing $\nu \mapsto \mathrm{OT}_\eps(\mu, \nu)$ can lead to the undesirable behavior where the resulting measure has support smaller than $\mu$ \cite{feydy2019interpolating}.
To avoid this, one can use the \textit{Sinkhorn divergence}
\begin{equation}
\label{eq:def-sinkdiv}
    S_\eps(\mu, \nu) \vc = \mathrm{OT}_\eps(\mu, \nu) - \frac{\mathrm{OT}_\eps(\mu, \mu)}{2} - \frac{\mathrm{OT}_\eps(\nu, \nu)}{2},
\end{equation}
introduced by Genevay et al. \cite{genevay2018learning},
which satisfies $S_\eps \geq 0$ and $S_\eps(\mu, \nu) = 0$ if and only if $\mu = \nu$ \cite{feydy2019interpolating}. Such properties also allow Lavenant et al. \cite{lavenant2025riemannian} to define a formal Riemannian metric $g^\eps$, which we henceforth call the \textit{Sinkhorn Riemannian metric}, by
\begin{equation}
\label{eq:g-eps-def}
    g^\eps_\mu(\dot{\mu}, \dot{\mu}) \vc = \lim_{t \to 0} \frac{S_\eps(\mu_t, \mu_0)}{t^2},
\end{equation}
where $\{\mu_t\}_{t \in (-\delta, \delta)}$ is a path satisfying some regularity assumptions and $\dot{\mu}$ is its derivative (in an appropriate sense) at $t = 0$. 

Naturally, the Sinkhorn Riemannian metric should be compared with the formal Riemannian structure of Wasserstein-2 space introduced by Otto \cite{otto2001geometry}. This is often defined as the $L^2(\mu)$ inner product on the "tangent space"
\begin{equation}
\label{eq:wasserstein-tangent-space}
T_\mu \mathcal{P}_2(\R^d) \vc = \overline{ \{ \nabla \varphi \colon \varphi \in C_c^\infty(\R^d) \}}^{L^2(\mu)}.
\end{equation}
% the formal Riemannian structure of Wasserstein-2 space is given by
The similarity to (\ref{eq:g-eps-def}) can be seen by taking $\mu_0 \in \mathcal{P}_2(\R^d)$ and $\mu_t = (F_t)_{\#}\mu_0$ for $F_t(x) \vc= x + tv(x)$, upon which \cite[Proposition 8.5.6]{ambrosio2008gradient} states that
\[  \lim_{t \to 0} \frac{W_2(\mu_t, \mu_0)^2}{t^2} = \|v\|_{L^2(\mu)}^2. \]
To highlight the parallels with (\ref{eq:g-eps-def}), for $\dot{\mu} = -\nabla \cdot (v \mu)$ with $v \in T_\mu \mathcal{P}_2(\R^d)$, we write
\[ g^0_\mu(\dot{\mu}, \dot{\mu}) = \|v\|_{L^2(\mu)}^2. \]
Closely related is the dynamical interpretation of optimal transport, given by the Benamou-Brenier formula
\[ W_2(\mu_0, \mu_1)^2 = \inf_{(\mu_t, v_t)} \left\{ \int_0^1 \|v_t\|^2_{L^2(\mu_t)} dt \colon \partial_t \mu_t + \nabla \cdot (v_t\mu_t) = 0 \right\}, \]
where the infimum is over curves $t \mapsto \mu_t$ from $\mu_0$ to $\mu_1$ satisfying appropriate regularity conditions and the continuity equation in the distributional sense \cite{benamou2000computational}.

Despite a number of works on the behavior of EOT as $\eps\to 0^+$, to the best of our knowledge, a proof of
\begin{equation}
\label{eq:conv-of-metrics}
\lim_{\eps \to 0^+} g^\eps_\mu(\dot{\mu}, \dot{\mu}) = g^0_\mu(\dot{\mu}, \dot{\mu})
\end{equation}
for $\dot{\mu} = -\nabla \cdot (v \mu)$ with $v \in T_\mu \mathcal{P}_2(\R^d)$ is still lacking, apart from when $\mu$ has finite support \cite{mordant2026convergence}. The primary purpose of this paper is to prove that (\ref{eq:conv-of-metrics}) holds for $\dot{\mu} = -\nabla \cdot (\mu \nabla \varphi)$ with $\varphi \in C_c^\infty(\R^d)$ and $\mu$ with compact support, bounded density $\rho$ and finite Fisher information (\cref{thm:g-mu-convergence}). We also record a few results on the self-transport problem (i.e., (\ref{eq:eot-primal}) with $\mu = \nu$) which may be of independent interest. For example, with additional regularity assumptions on $\mu$, we prove the convergence of the Dirichlet forms (with appropriate scaling)
\begin{equation}
\label{eq:dirich-form-conv}
\lim_{\eps \to 0^+} \frac{2}{\eps}  \int \|\varphi(y) - \varphi(x)\|^2 d\pi_{\mu, \mu}^\eps(x, y) = \int \|\nabla \varphi\|^2 d\mu,
\end{equation}
where $\pi_{\mu, \mu}^\eps$ is the optimal coupling in the EOT problem (\ref{eq:eot-primal}) for $\mu = \nu$ (\cref{thm:dirichlet-form-conv}).

\subsection{Related work}
The Riemannian structure induced by Sinkhorn divergences has received increased interest since the work from Lavenant et al. \cite{lavenant2025riemannian}, which provides a helpful formula for $g^\eps_\mu$, as well as a number of key properties that we will use here. For example, see recent work studying the geodesics \cite{lavenant2026approximation}, Levi-Civita connection \cite{saidi2026second, navas2026information} and gradient flows \cite{hardion2025gradient} in this geometry.

We remark that (\ref{eq:g-eps-def}) can be viewed as $1/2$ of the second derivative of $t \mapsto S_{\eps}(\mu_t, \mu_0)$ at $t = 0$. Defining a Riemannian metric in terms of the Hessian of a divergence is central to information geometry \cite{amari2016information}, and $g^\eps_\mu$ also appears in earlier work by Shen et al. \cite{shen2020sinkhorn} under the name \textit{Sinkhorn information matrix}.

There is also a large literature around the convergence of $\mathrm{OT}_\eps$, the optimal plans and the dual potentials as $\eps \to 0^+$; see, e.g., \cite{pooladian2021entropic, carlier2017convergence, pal2024difference, nutz2022introduction, nutz2022entropic, chiarini2023gradient} and references therein. Work on the convergence of $g^\eps_\mu$ as $\eps \to 0^+$ is more scant. Insofar as we are aware, when $\mu$ is absolutely continuous with respect to the Lebesgue measure, it is limited to the informal argument presented by Lavenant et al. in \cite[Section 4.4]{lavenant2025riemannian}, which builds off of work from Mordant \cite{mordant2024entropic}. Using the Laplace approximation
\begin{equation}
    \label{eq:laplace}
    \frac{1}{(\pi \eps)^{d/2}} \int \exp \left( -\frac{\|x-y\|^2}{\eps} \right) f(y) dy = f(x) - \frac{\eps}{4} \Delta f(x) + o(\eps)
\end{equation}
for $f\colon \R^d \to \R$ which is, say, smooth and compactly supported (though this may be loosened),
together with the fixed point equation for the self-transport Schr\"odinger potentials $f_{\mu, \mu}^\eps$ (see (\ref{eq:schrodinger-1-1}) below), they argue that we should have
\begin{equation}
\label{eq:I-K-mu-eps}
\varphi - K_\mu^\eps[\varphi] = \frac{\eps}{4} \left( \Delta \varphi - \nabla \log \rho \cdot \nabla \varphi \right) + o(\eps), 
\end{equation}
where $\rho$ is the density of $\mu$ and $K_\mu^\eps$ is a Markov operator constructed from the optimal coupling $\pi_{\mu, \mu}^\eps$ (see \cref{subsec:sinkhorn} for details).
From our understanding, one challenge to making this approach rigorous is that the error in the Laplace approximation typically depends on a bound on the derivatives of $f$ (ideally of order 4 for an $O(\eps^2)$ error). In the context of (\ref{eq:schrodinger-1-1}), we would like to take $f$ to be (a scaled version of) $\exp\left(f_{\mu, \mu}^\eps/\eps \right)\rho$, and it is not clear when one can uniformly bound its derivatives independent of $\eps$. One should also be careful whenever dividing by $\rho$ if it is not bounded away from 0. Even more, to convert (\ref{eq:I-K-mu-eps}) to the convergence of $g^\eps_{\mu}$, we need to (pseudo-)invert $I - K_\mu^\eps$.

The present paper primarily builds off of the strategy in \cite{mordant2026convergence}, where we showed that the desired convergence in (\ref{eq:conv-of-metrics}) holds when $\mu$ has finite support and $\dot{\mu} = -\nabla \cdot (v \mu)$ for any vector field $v \colon \supp \mu \to \R^d$. The main ingredients there were (i) a particular decomposition 
\begin{equation}
\label{eq:preview-decomp}
g^\eps_\mu(\dot{\mu}, \dot{\mu}) = \int v(x)^\top v(y) d\pi_{\mu, \mu}^\eps(x, y) +  r^\eps_\mu(\dot{\mu}, \dot{\mu}) + s^\eps_\mu(\dot{\mu}, \dot{\mu}),
\end{equation}
which also holds in our setting (see \cref{lemma:decomp-general} and (\ref{r-eps-s-eps-def})); (ii) a variational argument to handle the inverse of $I - K_\mu^\eps$, which we modify for the current paper in \cref{subsec:disc-grad} and \cref{lemma:h-eps-divergence}; and (iii) an \textit{exponential} rate of convergence, i.e., $O(e^{-c/\eps})$ for some $c > 0$, of the optimal self-transport plan for a finitely supported measure as $\eps \to 0^+$ \cite{weed2018explicit} (see also \cite[Proposition 3.1]{mordant2026convergence}). 
When $\mu$ is finitely supported, this $O(e^{-c/\eps})$ rate allowed us to prove
\begin{equation}
    \label{eq:r-s-conv}
    r_\mu^\eps(\dot{\mu}, \dot{\mu}) \xrightarrow{\eps \to 0^+} 0, \quad s_\mu^\eps(\dot{\mu}, \dot{\mu}) \xrightarrow{\eps \to 0^+} 0
\end{equation}
at a rate of $O\left(\frac{1}{\eps}e^{-c/\eps}\right)$, while
\begin{equation} 
\label{eq:tilde-g-eps-conv}
\int v(x)^\top v(y) d\pi_{\mu, \mu}^\eps(x, y) \xrightarrow{\eps \to 0^+} \int \|v\|^2 d\mu. 
\end{equation}
Under the assumptions for the current paper, $v = \nabla \varphi$ for $\varphi \in C_c^\infty(\R^d)$ and $\mu$ has finite entropy, so that (\ref{eq:tilde-g-eps-conv}) also holds for us by the narrow convergence of $\pi_{\mu, \mu}^\eps$ as $\eps \to 0^+$
\cite{carlier2017convergence}.
Unfortunately, as shown in \cite[Section 3.3]{mordant2026convergence}, (\ref{eq:r-s-conv}) may not hold when $\mu$ is absolutely continuous with respect to the Lebesgue measure. As such, the proof in \cite{mordant2026convergence} does not directly extend to measures with density without some modification.

In some sense, the key observation in the present work is that under our assumptions on $\mu$, 
$-r_\mu^\eps(\dot{\mu}, \dot{\mu})$ and $s_\mu^\eps(\dot{\mu}, \dot{\mu})$ should both approximate 
\[ \frac{4}{\eps} \mathcal{E}_\mu^\eps (\varphi) = \frac{2}{\eps}  \int \|\varphi(y) - \varphi(x)\|^2 d\pi_{\mu, \mu}^\eps(x, y) \]
for small $\eps > 0$.
Here $\mathcal{E}_\mu^\eps$ is a Dirichlet form arising the self-transport problem, to be introduced in more detail in \cref{subsec:disc-grad}. This approximation is obtained by modifying the proof of \cite[Lemma 1]{pmlr-v162-pooladian22a}, which we will discuss in \cref{subsec:error-bounds}, along with Taylor expanding $\varphi$.
With this observation, one can adapt the variational argument from \cite{mordant2026convergence} appropriately.

% The definition of the tangent space (\ref{eq:wasserstein-tangent-space}) can then be understood by observing that $v \in T_\mu \mathcal{P}_2(\R^d)$ if and only if
% \begin{equation}
% \label{eq:minimal-l2}
%     \left\| v+ w \right\|_{L^2(\mu)} \geq \|v\|_{L^2(\mu)}
% \end{equation}
% for all vector fields $w \in L^2(\mu)$ such that $\dive(w\mu) = 0$ \cite[Lemma 8.4.2]{ambrosio2008gradient}.

\subsection{Notation and assumptions}

\subsubsection{General notation}
 We use $\mathcal{P}(\X)$ to denote the set of Borel probability measures on $\X \subset \R^d$, $\mathcal{P}^{ac}(\X)$ to denote the set of measures in $\mathcal{P}(\X)$ which are absolutely continuous with respect to the Lebesgue measure, and $\mathcal{P}_2(\R^d)$ to denote the set of measures in $\mathcal{P}(\R^d)$ with finite second moment.
 
 We use $\nabla$ and $\nabla \cdot$ for the typical gradient and divergence, respectively, understood in the weak sense if necessary. In contrast, $\grad$ will be used for a discrete version of the gradient, and $\dive_\mu^\eps$ will denote its negative adjoint.
We will introduce $\grad$ and $\dive_\mu^\eps$ more precisely in \cref{subsec:disc-grad}.
Likewise, $\Delta = -\nabla \cdot \nabla$ denotes the Laplacian on $\R^d$, in comparison to $\L_\mu^\eps \vc= -\dive_\mu^\eps \circ \grad$. We use $\nabla^2$ for the Hessian on $\R^d$.

For $\varphi \in C_c^\infty(\R^d)$, we define
\begin{equation}
\label{eq:d-varphi-def}
D_\varphi(x, y) \vc = \varphi(x) - \varphi(y) - (x-y) \cdot \nabla \varphi(y).
\end{equation}
If $\varphi$ is strictly convex, (\ref{eq:d-varphi-def}) is the Bregman divergence. However, we will not assume that $\varphi$ is strictly convex, since we will only need the bound
\begin{equation}
\label{eq:upper-bound-d-varphi}
\left| D_\varphi(x, y) \right| \leq C_\varphi \|x-y\|^2 
\end{equation}
for all $x, y$ in the closure $\lomega$ of a bounded open set $\Omega$, where $C_\varphi > 0$ can be written in terms of a uniform bound on the second derivatives of $\varphi$.

 \subsubsection{Assumptions}
Unless otherwise specified, we will adopt the following assumptions on $\X, \dot{\mu}, \mu$ and $v = \nabla \varphi$:
% \begin{assumption}[Assumptions on $\mu, \dot{\mu}$, $v$, $\varphi$]
% \label{assump:general-assump}
%     
% \end{assumption}
\begin{assumption}
\label{assump:mu-v}
Let $\X \subset \R^d$ be compact; without loss of generality, we take it to be the closure of a bounded open set.
Assume that $\mu \in \mathcal{P}^{ac}(\X)$ has density $\rho$ (with respect to the Lebesgue measure $dx$), which is bounded from above and satisfies $\sqrt{\rho} \in H^1(\R^d)$. We denote the Fisher information of $\mu$ by
    \[ I(\mu) \vc= 4\int \left| \nabla \sqrt{\rho} \right|^2 dx. \]
    Suppose moreover that $v = \nabla \varphi$ for some $\varphi \in C_c^\infty(\R^d)$, and $\dot{\mu} \in C^1(\X)^*$ is given by $\dot{\mu} = -\nabla \cdot (v\mu),$ understood in the weak sense:
    \[ \langle \dot{\mu}, \psi \rangle = \int \nabla \psi \cdot v \ d\mu \]
    for all $\psi \in C^1(\X).$
\end{assumption}

In fact, from our proofs, we will see that it is enough to take $\dot{\mu} = -\nabla \cdot (\mu\nabla \varphi)$ for $\varphi \colon \R^d \to \R$ which is $C^2$ (without loss of generality, we can assume that $\varphi$ is compactly supported, since $\mu$ is compactly supported and $\dot{\mu}$ only depends on the values of $\nabla \varphi$ on $\supp  \mu$).
Throughout this paper, multiplicative constants may depend on the dimension $d$, $\mu$ and the derivatives of $\varphi$ of order $1$ and $2$. 

Assumption \ref{assump:mu-v} will be enough for our main result (\cref{thm:g-mu-convergence}) on the convergence of the Sinkhorn Riemannian metric as $\eps \to 0^+.$
% As noted in the introduction, we also study the Dirichlet form $\mathcal{E}_\mu^\eps$ for each $\eps > 0$ in \cref{subsec:disc-grad}. 
% In \cref{sec:dirich}, we show that
% \[ \lim_{\eps \to 0^+} \frac{4}{\eps}\mathcal{E}_\mu^\eps(\varphi) = \int \|\nabla \varphi\|^2 d\mu. \]
As stated in (\ref{eq:dirich-form-conv}), we will also study the behavior of the Dirichlet forms as $\eps \to 0^+$ in \cref{thm:dirichlet-form-conv}. For this, we will assume some additional regularity conditions:
\begin{assumption}
\label{assump:mu-addl-regularity}
In addition to Assumption \ref{assump:mu-v}, suppose that $\Omega \subset \R^d$ is a bounded open set with $C^1$ boundary, and that the density $\rho$ of $\mu\in \mathcal{P}(\overline{\Omega})$ satisfies
\begin{enumerate}[label = (\roman*)]
    \item $\rho(x) > 0$ for all $x \in \Omega$,
    \item $\rho(x) = 0$ for all $x \in \partial \Omega$,
    \item $\widetilde{\rho} \vc= \sqrt{\rho} \in C^2(\overline{\Omega})$.
\end{enumerate}
Define also
   $W(x) \vc= -\log \rho(x)$ 
   for $x \in \Omega$.
\end{assumption}

\section{Preliminaries}

In this section, we first present some background on entropic optimal transport and the Riemannian structure induced by Sinkhorn divergences. In \cref{subsec:disc-grad}, we will introduce the discrete gradient $\grad$ and its negative adjoint $\dive_\mu^\eps$, as well as the operator
\[ \L_\mu^\eps \vc = -\dive_\mu^\eps \circ \grad \]
and the Dirichlet form $\mathcal{E}_\mu^\eps$.
These will be crucial for our proofs in Sections \ref{sec:conv} and \ref{sec:dirich}.

\subsection{Entropic optimal transport}
\label{subsec:sinkhorn}
We start with some background on EOT, which can be found in, e.g., \cite{peyre2019computational, nutz2022introduction, chewi2024statisticaloptimaltransport, leonard2013survey}.
Recall from the introduction that
for $\X \subset \R^d$ compact, $\mu, \nu \in \mathcal{P}(\X)$ and $\eps > 0$, 
\begin{equation}
\label{eq:primal}
    \mathrm{OT}_\eps(\mu, \nu) \vc= \inf_{\pi \in \Pi(\mu, \nu)} \int \|x-y\|^2 d\pi(x, y) + \eps \mathrm{KL}(\pi | \mu \otimes \nu).
\end{equation}
Notably, (\ref{eq:primal}) admits a dual
\begin{equation}
    \label{eq:ent-reg-ot-dual}
    \mathrm{OT}_\eps(\mu, \nu) = \sup_{f, g \in C(\X)} \int f d\mu + \int g d\nu - \eps \int \left( \exp\left( \frac{f(x) + g(y) - \|x-y\|^2}{\eps}\right)-1 \right)d(\mu \otimes \nu)(x, y),
\end{equation} 
which has maximizers $f_{\mu, \nu}^\eps, g_{\mu, \nu}^\eps \in C(\X)$, also known as the Schr\"odinger potentials, that are unique up to an additive constant. In addition, the Schr\"odinger potentials satisfy
\begin{align}
\label{eq:schrodinger-1-1}
\begin{split}
f_{\mu, \nu}^\eps(x) &= -\eps \log \left( \int \exp \left( \frac{g_{\mu, \nu}^\eps(y) - \|x-y\|^2}{\eps} \right) d\nu(y) \right) \\
g_{\mu, \nu}^\eps(y) &= -\eps \log \left( \int \exp \left( \frac{f_{\mu, \nu}^\eps(x) - \|x-y\|^2}{\eps} \right) d\mu(x) \right) 
\end{split}
\end{align}
and moreover
\begin{equation}
\label{eq:optimal-coupling-form}
    d\pi_{\mu, \nu}^\eps(x, y) \vc= \exp \left( \frac{f_{\mu, \nu}^\eps(x) + g_{\mu,\nu}^\eps(y) - \|x-y\|^2}{\eps} \right)d(\mu \otimes \nu)(x, y)
\end{equation}
is the optimal coupling for (\ref{eq:primal}). 
Since we assumed that $\mu, \nu$ have compact support, by (\ref{eq:schrodinger-1-1}), we can extend $f_{\mu, \nu}^\eps, g_{\mu, \nu}^\eps$ to smooth functions on $\R^d.$

When $\mu = \nu$, we can choose the Schr\"odinger potentials so that $f_{\mu, \mu}^\eps = g_{\mu, \mu}^\eps$. We will use this convention for this paper. With this convention, let
\[
    k_\mu^\eps(x, y) \vc = \exp \left( \frac{f_{\mu, \mu}^\eps(x) + f_{\mu,\mu}^\eps(y) - \|x-y\|^2}{\eps} \right),
\]
so that $d\pi^\eps_{\mu, \mu}(x, y) = k_\mu^\eps(x, y) d(\mu \otimes \mu) (x, y)$. 
Following \cite{lavenant2025riemannian}, let $\mathcal{H}_\mu^\eps$ denote the unique reproducing kernel Hilbert space (RKHS) of functions on $\X$ with kernel $\kk_\mu^\eps$. Such a RKHS is guaranteed by the Moore-Aronzajn theorem \cite{aronszajn1950theory}; $k_\mu^\eps$ is a positive definite kernel since the Gaussian kernel is positive definite. In addition, define
\begin{equation} 
\label{eq:K_mu^eps-def}
K_\mu^\eps[\psi](y) \vc =  \int \psi(x) \kk_\mu^\eps(x, y) d\mu(x) 
\end{equation}
for $\psi \in L^1(\mu),$ as well as
\[ H_\mu^\eps[\dot{\mu}](y) \vc = \langle \dot{\mu}, \kk_\mu^\eps(\cdot, y) \rangle, \quad T^\eps_{\mu}(y) \vc = \int x \kk_\mu^\eps(x, y) d\mu(x). \]
The function $T_\mu^\eps$ is precisely the entropic map (e.g., \cite{chewi2024statisticaloptimaltransport, pooladian2021entropic}) for the self-transport problem at $\mu$.

\subsubsection{Riemannian geometry of Sinkhorn divergences}
In what follows, if a Banach space $\mathcal{F}$ of functions on $\X$ contains the constant function $\ind_{\mathcal{X}}$ (i.e., $\ind_\mathcal{X}(x) \vc = 1$ on $x \in \mathcal{X}$), $\mathcal{F}/\R$ is the Banach space from quotienting out $\mathrm{span}(\left\{\ind_\mathcal{X}\right\})$. Let $k \in \Z_{\geq 0}$.
In \cite{lavenant2025riemannian}, Lavenant et al. take a path $\{\mu_t\}_{t \in (-\delta, \delta)} \subset \mathcal{P}(\X)$ with $\mu_0 = \mu$ which is continuously differentiable in $C^k(\X)^*$ with the weak-* topology, and show that
\begin{equation}
\label{eq:hess-sink}
    g^\eps_{\mu}(\dot{\mu}, \dot{\mu}) \vc = \lim_{t \to 0} \frac{S_\eps(\mu_0, \mu_t)}{t^2} = \frac{\eps}{2} \langle \dot{\mu}, (I - (K_\mu^\eps)^2)^{-1} H_\mu^\eps [\dot{\mu}] \rangle,
\end{equation}
where $\dot{\mu}$ is the derivative of $\{\mu_t\}_{t \in (-\delta, \delta)}$ at $t = 0$. The operator $I - (K_\mu^\eps)^2$ should be understood as an operator from $C^k(\X) / \R$ to itself; \cite{lavenant2025riemannian} shows that it has a bounded inverse, so that the right-hand side of (\ref{eq:hess-sink}) is well-defined. 

Working under Assumption \ref{assump:mu-v}, making $\X$ larger if necessary, we can take $k = 1$ and $\mu_t = (F_t)_{\#}\mu$ for $F_t(x) \vc= x + t\nabla \varphi(x)$ when $|t|$ is small enough, so that $\dot{\mu} = -\nabla \cdot ( \mu\nabla \varphi).$
For us, it will be convenient to use the following expression from \cite{mordant2026convergence} for $g^\eps_\mu$:

\begin{lemma}[{\cite[Lemma 3.1]{mordant2026convergence}}]
\label{lemma:decomp-general}
Let $\X \subset \R^d$ be the closure of a bounded open set. If $\{\mu_t\}_{t \in (-\delta, \delta)} \subset \mathcal{P}(\X)$ is continuously differentiable in $C^1(\X)^*$ with the weak-* topology and its derivative at $t = 0$ is given by $\dot{\mu} = - \nabla \cdot (v \mu)$ for $\mu = \mu_0$ and a vector field $v \colon \X \to \R^d$ in $L^1(\mu),$ then
\begin{equation}
\label{eq:h-mu}
\frac{\eps}{2}H^\eps_\mu[\dot{\mu}](y) =  \int k^\eps_\mu(x, y) (y - T^\eps_{\mu}(x)) \cdot v(x) d\mu(x),
\end{equation}
\begin{equation}
    \label{eq:h-mu-norm}
    \frac{\eps}{2}\|H^\eps_\mu[\dot{\mu}]\|_{\mathcal{H}_\mu^\eps}^2 = \int v(x)^\top v(y)  + \frac{2}{\eps} \left(v(x)^\top \left( y - T^\eps_{\mu}(x)\right)\left(x - T^\eps_{\mu}(y) \right)^\top v(y) \right) d\pi_{\mu, \mu}^\eps(x, y),
\end{equation}
and $g^\eps_\mu$ has the decomposition
\begin{equation}
\label{eq:decomp-general}
g^\eps_\mu (\dot{\mu}, \dot{\mu}) = \frac{\eps}{2}\left( \|H^\eps_\mu[\dot{\mu}]\|_{\mathcal{H}_\mu^\eps}^2 +  \langle H_\mu^\eps[\dot{\mu}], K_\mu^\eps (I- (K_\mu^\eps)^2)^{-1} H_\mu^\eps[\dot{\mu}] \rangle_{L^2(\mu)/\R} \right).
\end{equation}
\end{lemma}
% Here $L^2(\mu)/\R$ denotes quotienting out $\mathrm{span}\{\ind_\X\}$, where $\ind_\X(x) = 1$ for all $x \in \X$. One can show, from manipulating the definitions, that $H_\mu^\eps[\dot{\mu}]$ is orthogonal to $\ind_\X$ in both $\mathcal{H}_\mu^\eps$ and $L^2(\mu)$ (see \cite{lavenant2025riemannian} or \cite{mordant2026convergence}).
To relate to the discussion in the introduction (namely around (\ref{eq:preview-decomp})), take
\begin{align}
\label{r-eps-s-eps-def}
\begin{split}
    % \widetilde{g}^\eps_\mu(\dot{\mu}, \dot{\mu}) &\vc = \int v(x)^\top v(y) d\pi_{\mu, \mu}^\eps(x, y) \\
    r^\eps_\mu(\dot{\mu}, \dot{\mu}) &\vc = \frac{2}{\eps} \int \left(v(x)^\top \left( y - T^\eps_{\mu}(x)\right)\left(x - T^\eps_{\mu}(y) \right)^\top v(y) \right) d\pi_{\mu, \mu}^\eps(x, y), \\
    s^\eps_\mu(\dot{\mu}, \dot{\mu}) &\vc = \frac{\eps}{2}\langle H^\eps_\mu[\dot{\mu}], K^\eps_\mu (I- (K^\eps_\mu)^2)^{-1} H^\eps_\mu[\dot{\mu}] \rangle_{L^2(\mu)/\R}.
    \end{split}
\end{align}
% in which case (\ref{eq:decomp-general}) becomes
% \[ g_\mu^\eps(\dot{\mu}, \dot{\mu}) = \widetilde{g}^\eps_\mu(\dot{\mu}, \dot{\mu}) +  r^\eps_\mu(\dot{\mu}, \dot{\mu}) + s^\eps_\mu(\dot{\mu}, \dot{\mu}). \]

% Since $\mu$ has a density with respect to the Lebesgue measure and finite entropy,
% \[ \lim_{\eps \to 0^+} \widetilde{g}^\eps_\mu(\dot{\mu}, \dot{\mu}) = \int \|v\|^2 d\mu \]
% by the narrow convergence of $\pi_{\mu, \mu}^\eps$ as $\eps \to 0^+$
% \cite{carlier2017convergence}.
% Therefore, the key is to show that
% \begin{equation}
%     \label{eq:sufficient}
%     % \left| r_\mu^\eps(\dot{\mu}, \dot{\mu}) - s_\mu^\eps(\dot{\mu}, \dot{\mu}) \right| = o(1)
%     \lim_{\eps \to 0^+} \frac{\int a^\eps(x, y) a^\eps(y, x) d\pi_{\mu, \mu}^\eps(x, y) + \langle h^\eps, K_\mu^\eps (I- (K_\mu^\eps)^2)^{-1} h^\eps \rangle_{L^2(\mu)/\R}}{\eps}   = 0.
% \end{equation}

\subsection{Discrete gradients and divergences}
\label{subsec:disc-grad}
The key to our approach is to define appropriate notions of a divergence and gradient, which are analogous to the graph divergence and gradient used in \cite{mordant2026convergence} to prove the convergence of $g^\eps$ as $\eps \to 0^+$ for finitely supported measures. For $\psi \in C_c(\R^d)$ and $F \in C_c(\R^d \times \R^d)$, define
    \begin{equation}
    \label{eq:grad-div-def}
    \mathrm{grad} \ \psi (x, y) \vc = \psi(y) - \psi(x), \ \ \dive^\eps_\mu F(x) \vc = \int k_\mu^\eps(x, y) F(x, y) d\mu(y). 
    \end{equation}
    % \begin{align*}
    % \frac{1}{2}\int \|\psi(y) - \psi(x)\|^2 k_\mu^\eps(x, y) d\mu(x) d\mu(y) &\leq  \int \left(\|\psi(y)\|^2 + \| \psi(x)\|^2 \right) k_\mu^\eps(x, y) d\mu(x) d\mu(y) = 2\|\psi\|^2_{L^2(\mu)}
    % \end{align*}
    One can check that for $\psi \in C_c(\R^d)$ and $F \in C_c(\R^d \times \R^d)$,
    \[   
    \frac{1}{2}\int \left|\psi(y) - \psi(x)\right|^2 k_\mu^\eps(x, y) d\mu(x) d\mu(y) \leq  2\|\psi\|^2_{L^2(\mu)}
 \]
    and by Jensen's inequality,
    \[ \left\| \dive_\mu^\eps F \right\|^2_{L^2( \mu)} = \int \left| \int k_\mu^\eps(x, y) F(x, y) d\mu(y) \right|^2 d\mu(x) \leq \int \left| F(x, y) \right|^2 k_\mu^\eps(x, y) d\mu(x) d\mu(y). \]
    Therefore, we can extend $\mathrm{grad}$ and $\dive_\mu^\eps$ to bounded linear operators
    \[ \grad \colon L^2( \mu) \to V^\eps, \quad \dive_\mu^\eps \colon V^\eps \to L^2(\mu), \]
    where $V^\eps$ is the closure of $\{ F\in C_c(\R^d \times \R^d) \colon F(x, y) = -F(y, x) \ \forall x, y \in \R^d \}$ in $L^2( \widetilde{\mu}^\eps)$ for
    \begin{equation}
    \label{eq:def-tilde-mu-eps}
        \widetilde{\mu}^\eps \vc = \frac{1}{2} k_\mu^\eps \mu \otimes \mu = \frac{1}{2}\pi_{\mu, \mu}^\eps.
    \end{equation}
    The definition of $V^\eps$ and $\widetilde{\mu}^\eps$ (in particular, the factor of $1/2$) are so that $\dive_\mu^\eps$ is the negative adjoint of $\grad$ (see \cref{lemma:grad-div-prop}).
Furthermore, define the operator $\L_\mu^\eps \colon L^2(\mu) \to L^2(\mu)$, analogous to a (weighted) Laplacian, by
\begin{equation}
    \L_\mu^\eps \vc = -\dive_\mu^\eps \circ \grad 
\end{equation}
and the associated Dirichlet form by
\begin{equation}
    \label{eq:def-dirich-form}
    \mathcal{E}_\mu^\eps(\psi) \vc = \|\grad \psi\|^2_{L^2(\widetilde{\mu}^\eps)}
\end{equation}
for $\psi \in L^2(\mu).$
We now list some properties of $\grad$ and $\dive_\mu^\eps$, which are standard to check and analogous to those used in \cite{mordant2026convergence} for the graph gradient and divergence.
\begin{lemma}
\label{lemma:grad-div-prop}
    With $\grad \colon L^2( \mu) \to V^\eps$ and $\dive_\mu^\eps \colon V^\eps \to L^2(\mu)$ defined as above, the following hold:
    \begin{enumerate}[label = (\roman*)]
        \item $\dive_\mu^\eps = - (\grad)^*$;
        \item $\L_\mu^\eps  = I - K^\eps_\mu$, where $K^\eps_\mu$ is defined in (\ref{eq:K_mu^eps-def});
        \item Suppose $F \in V^\eps$ and $u \in L^2(\mu)$ satisfy $\mathcal{L}_\mu^\eps u = \dive_\mu^\eps F$, or equivalently, $\dive_\mu^\eps(\grad  u +F ) = 0$. Then \[\|\grad  u\|_{L^2(\widetilde{\mu}^\eps)} \leq \|F\|_{L^2(\widetilde{\mu}^\eps)}.\] 
        % and
        % \begin{equation}
        % \label{eq:div-F-u-ineq}
        % \left|\langle \dive_\mu^\eps F, u  \rangle_{L^2(\mu)} \right| = \left| \langle F, \grad \ u \rangle_{L^2(\widetilde{\mu}^\eps)} \right| \leq \|F\|_{L^2(\widetilde{\mu}^\eps)} \|G\|_{L^2(\widetilde{\mu}^\eps)}.  
        % \end{equation}
    \end{enumerate}
\end{lemma}

    \begin{proof}
   For (i), we check that for $\psi \in C_c(\R^d)$ and $F \in C_c(\R^d \times \R^d)$ such that $F(x, y) = - F(y, x)$ for all $x, y \in \R^d$,
    \begin{align*}
    \langle \grad  \psi, F \rangle_{L^2(\widetilde{\mu}^\eps)} &= \frac{1}{2} \int (\psi(y) - \psi(x)) F(x, y) k_\mu^\eps(x, y) d\mu(x) d\mu(y) \\ 
    &=  - \langle \dive_\mu^\eps F, \psi \rangle_{L^2( \mu)},
    \end{align*}
    where the last line follows from a symmetry argument. The equality in (ii) follows from the definitions. 
    For (iii), $\Ima \grad$ is orthogonal to $\ker \dive_\mu^\eps$ in $L^2(\widetilde{\mu}^\eps)$, since $\dive_\mu^\eps = - (\grad)^*.$ 
    By assumption, $F + \grad \ u \in \ker \dive_\mu^\eps$, so $\|\grad  u\|_{L^2(\widetilde{\mu}^\eps)} \leq \|F\|_{L^2(\widetilde{\mu}^\eps)}.$
    % , which implies (\ref{eq:div-F-u-ineq}) upon an application of Cauchy-Schwarz.
\end{proof}

We conclude this section with two remarks.
\begin{remark}[Characterization of the tangent space of Wasserstein-2 space]
With a change of variables, we can see the parallels between (iii) in \cref{lemma:grad-div-prop} and the fact that if a vector field $v \in L^2(\mu)$ belongs to $T_\mu \mathcal{P}_2(\R^d)$, which we recall is the closure of $ \overline{ \{ \nabla \varphi \colon \varphi \in C_c^\infty(\R^d) \}}$ in $L^2(\mu)$, then
\[
     \|v\|_{L^2(\mu)} \leq \left\| v+ w \right\|_{L^2(\mu)}
\]
for all vector fields $w \in L^2(\mu)$ such that $\nabla \cdot (w\mu) = 0$. (The converse is also true \cite[Lemma 8.4.2]{ambrosio2008gradient}.)
\end{remark}

\begin{remark}[Interpretation via a Markov chain]
As observed in \cite[Remark 3.10]{lavenant2025riemannian}, for each fixed $\eps > 0$, $K_\mu^\eps$ is a Markov operator corresponding to the Markov chain with the transition kernel $x \mapsto k_\mu^\eps(x, y) d\mu(y)$. Therefore, $-\mathcal{L}_\mu^\eps =  K_\mu^\eps - I$ acts as a (discrete-time) generator of a Markov chain, extending the analogy between $\mathcal{L}_\mu^\eps$ and a (weighted) Laplace operator. 
\end{remark}

Lastly, we emphasize that when studying the limit as $\eps \to 0^+$, one should consider the scaling $\frac{4}{\eps}\mathcal{L}_\mu^\eps$; in particular, in \cref{thm:dirichlet-form-conv}, we will show that
\[   \frac{4}{\eps}\mathcal{E}_\mu^\eps(\varphi) = \frac{4}{\eps} \langle \varphi, \mathcal{L}_\mu^\eps \varphi \rangle_{L^2(\mu)} \xrightarrow{\eps \to 0^+} \int \|\nabla \varphi\|^2 d\mu \]
under Assumption \ref{assump:mu-addl-regularity}.

\section{Convergence of the Sinkhorn Riemannian metrics as $\eps \to 0^+$}
\label{sec:conv}

In this section, we will prove the convergence of $g_\mu^\eps(\dot{\mu}, \dot{\mu})$ as $\eps \to 0^+$. In light of \cref{lemma:decomp-general}, we define
\begin{align}
\label{eq:some-defs}
\begin{split}
    \widetilde{g}^\eps_\mu(\dot{\mu}, \dot{\mu}) &\vc = \int v(x)^\top v(y) d\pi_{\mu, \mu}^\eps(x, y), \\ a^\eps(x, y) &\vc = (y - T_\mu^\eps(x)) \cdot v(x), \\ h^\eps &\vc = \frac{\eps}{2} H_\mu^\eps [\dot{\mu}],
    \end{split}
\end{align}
so that \cref{lemma:decomp-general} reads
% \begin{align}
% \label{eq:decomp}
%     \begin{split}
%     h^\eps(y) &= \int k_\mu^\eps(x, y) a^\eps(x, y) d\mu(x), \\
% g_\mu^\eps(\dot{\mu}, \dot{\mu}) &= \widetilde{g}^\eps_\mu(\dot{\mu}, \dot{\mu}) +  \frac{2}{\eps} \left( \int a^\eps(x, y) a^\eps(y, x) d\pi_{\mu, \mu}^\eps(x, y) + \langle h^\eps, K_\mu^\eps (I- (K_\mu^\eps)^2)^{-1} h^\eps \rangle_{L^2(\mu)/\R} \right). 
% \end{split}
% \end{align}
\[ g_\mu^\eps(\dot{\mu}, \dot{\mu}) = \widetilde{g}^\eps_\mu(\dot{\mu}, \dot{\mu}) +  \frac{2}{\eps} \left( \int a^\eps(x, y) a^\eps(y, x) d\pi_{\mu, \mu}^\eps(x, y) + \langle h^\eps, K_\mu^\eps (I- (K_\mu^\eps)^2)^{-1} h^\eps \rangle_{L^2(\mu)/\R} \right).  \]
Our main result is the following:
\begin{theorem}
\label{thm:g-mu-convergence}
    Under Assumption \ref{assump:mu-v}, for any $\eps_0 > 0$, there exists $C > 0$ such that
    \[ \left| g_\mu^\eps(\dot{\mu}, \dot{\mu}) - \int \|\nabla \varphi\|^2 d\mu \right| \leq C\eps^{1/2} \]
    for all $\eps \in (0, \eps_0).$ In fact, we have
    \begin{equation}
    \label{eq:thm1}
        \left| \widetilde{g}^\eps_\mu(\dot{\mu}, \dot{\mu}) - \int \| \nabla \varphi\|^2 d\mu \right| = O\left(\eps\right),
    \end{equation}
    \begin{equation}
    \label{eq:thm2}
        \left| \frac{2}{\eps}  \int a^\eps(x, y) a^\eps(y, x) d\pi_{\mu, \mu}^\eps(x, y) + \frac{4}{\eps} \mathcal{E}_\mu^\eps(\varphi) \right|  = O \left( \eps^{1/2} \right),
    \end{equation}
    \begin{equation}
    \label{eq:thm3}
        \left| \frac{2}{\eps} \langle h^\eps, K_\mu^\eps (I- (K_\mu^\eps)^2)^{-1} h^\eps \rangle_{L^2(\mu)/\R} - \frac{4}{\eps} \mathcal{E}_\mu^\eps(\varphi) \right| = O \left( \eps^{1/2} \right)
    \end{equation}
    as $\eps \to 0^+.$
    % so that altogether,
    % \[ \left| g_\mu^\eps(\dot{\mu}, \dot{\mu}) - \int \|\nabla \varphi\|^2 d\mu \right| = O(\eps^{1/2}) \quad \text{as }\eps \to 0^+. \]
    % \[ \lim_{\eps \to 0} g_\mu^\eps(\dot{\mu}, \dot{\mu}) = \int \|\nabla \varphi\|^2 d\mu. \]
\end{theorem}
From tracking the constants in the proof, one can check that the $C> 0$ in \cref{thm:g-mu-convergence} can be expressed in terms of the following quantities: $\eps_0,$ the dimension $d$,
\begin{equation}
\label{eq:def-c-1-c-2}
C_1 \vc = \max_{x \in \R^d} \left\| \nabla \varphi(x) \right\|, \quad C_2 \vc = \max_{x \in \R^d} \left\| \nabla^2 \varphi(x) \right\|_{F},
\end{equation}
the Fisher information $I(\mu)$, the diameter of $\supp \mu$ and the second moment 
\[M_2 \vc = \int \|x\|^2 d\mu(x).\]
We use $\|\cdot\|_{F}$ to denote the Frobenius norm; however, since we allow dependence on the dimension $d$, the particular choice of norm is not important.

The rest of the section is organized as follows.
In \cref{subsec:error-bounds}, we first gather some error bounds related to the optimal entropic self-transport from $\mu$ to itself. In \cref{subsec:g-mu-convergence}, we will prove \cref{thm:g-mu-convergence}.

\subsection{Auxiliary bounds}
\label{subsec:error-bounds}

The purpose of this subsection is to record some bounds regarding $T_\mu^\eps$ and $\pi_{\mu, \mu}^\eps$. One of the bounds is from \cite[Lemma 1]{pmlr-v162-pooladian22a}, which we restate for the reader's convenience. The other bounds can be obtained as corollaries of \cite[Lemma 1]{pmlr-v162-pooladian22a} or by adapting its proof. 

To this end, let us recall the proof strategy for \cite[Lemma 1]{pmlr-v162-pooladian22a}. The first step is to use the modified dual formulation
\[ \mathrm{OT}_\eps (\mu, \mu) = \sup_{\eta \in L^1(\pi_{\mu, \mu}^\eps)} \int \eta(x, y) d\pi_{\mu, \mu}^\eps(x, y) - \eps \int \int \exp \left( \frac{\eta(x, y) - \|x-y\|^2}{\eps} \right) d\mu(x) d\mu(y) + \eps \]
from \cite{pooladian2021entropic}, and then test against
\[ \eta(x, y) = \eps \left( \chi(x, y) - \log Z_\eps - \log \rho(y) \right), \]
where $\chi$ is to be chosen below, and $Z_\eps \vc= (\pi \eps)^{d/2}$ is the normalizing constant so that \[p_x^\eps(y) \vc= \frac{1}{Z_\eps} \exp \left( - \frac{\|x-y\|^2}{\eps} \right)\] is the density for $\mathcal{N}(x, \frac{\eps}{2}I)$. Since $\mu$ has finite entropy, $\eta$ will be in $L^1(\pi_{\mu, \mu}^\eps)$ so long as $\chi$ is, and vice versa.
This implies that for any $\chi \in L^1(\pi_{\mu, \mu}^\eps)$,
% (by using the dynamical formulation for entropic optimal transport from \cite{chizat2020faster, conforti2021formula})
% \begin{equation}
% \label{eq:upper-bound-w-fi}
% \sup_{\chi \in L^1(\pi_{\mu, \mu}^\eps)} \int \chi d\pi_{\mu, \mu}^\eps - \int  \int \left( \exp \left( \chi(x, y) \right) - 1 \right) p_\eps^x(y) dy d\mu(x) \leq \frac{\eps}{4}I(\mu).  
% \end{equation}
\begin{equation}
\label{eq:upper-bound-w-fi}
\int \chi d\pi_{\mu, \mu}^\eps - \int  \int  \exp \left( \chi(x, y) \right)   p_x^\eps(y) dy d\mu(x) + 1 \leq \frac{\mathrm{OT}_\eps(\mu, \mu)}{\eps} + \log Z_\eps + \mathrm{Ent}(\mu).  
\end{equation}
By using the dynamical formulation for entropic optimal transport \cite{chizat2020faster, gigli2020benamou, gentil2017analogy, chen2016relation, conforti2021formula}, if $\mu$ satisfies Assumption \ref{assump:mu-v}, we can bound the right-hand side of (\ref{eq:upper-bound-w-fi}) with
\begin{equation}
\label{eq:fisher-info-upper-bound}
\frac{\mathrm{OT}_\eps(\mu, \mu)}{\eps} + \log Z_\eps + \mathrm{Ent}(\mu) \leq \frac{\eps}{4}I(\mu). 
\end{equation}
There is a difference in a factor of 2 with the proof of \cite[Lemma 1]{pmlr-v162-pooladian22a} since we use the cost $x, y \mapsto \|x-y\|^2$ instead of $x, y \mapsto \|x-y\|^2/2.$
With a judicious choice of $\chi$, one obtains the following:
\begin{lemma}
\label{lemma:old-error-bounds}
    For $\mu$ as in Assumption \ref{assump:mu-v}, the following hold:
    \begin{enumerate}[label = (\roman*)]
        \item For all $\eps > 0$, 
        \begin{equation}
        \label{eq:upper-bound-grad-f}
        4 \int \|x-T_\mu^\eps(x)\|^2 d\mu(x) = \int \left\| \nabla f^\eps_{\mu, \mu} \right\|^2d\mu \leq \frac{\eps^2}{4} I(\mu);
        \end{equation}
% where $I(\mu) \vc = 4 \int \|\nabla \sqrt{\rho}\|^2 $ is the Fisher information of $\mu$;
\item Let $M_2 \vc = \int \|x\|^2 d\mu(x)$. Then
\begin{align*}
    \left| \int \int y \cdot (y-x) d\pi_{\mu, \mu}^\eps(x, y) \right | &\leq \frac{\eps}{4}\sqrt{M_2} \sqrt{I(\mu)}  \\
    \int \|y-x\|^2 d\pi_{\mu, \mu}^\eps(x, y) &\leq \frac{\eps}{2}\sqrt{M_2} \sqrt{I(\mu)} \\
    \int \|y- T_\mu^\eps(x)\|^2 d\pi_{\mu, \mu}^\eps(x, y) &\leq \eps \sqrt{M_2}\sqrt{I(\mu)} + \frac{\eps^2}{8} I(\mu)
\end{align*}
for all $\eps > 0.$
% Therefore 
% \[ \int \left\| x- T_\mu^\eps(x) \right\|^2 d\mu(x) \leq \frac{\eps^2}{16} I(\mu)  \]
% so that 
% \begin{align*}
%    \left| \int \int y \cdot (y-x) k^\eps_\mu(x, y) d\mu(x) d\mu(y) \right | &= O(\eps) \\
% \int \|y-x\|^2 d\pi_{\mu, \mu}^\eps(x, y) &= O(\eps) \\
% \int \|y- T_\mu^\eps(x)\|^2 d\pi_{\mu, \mu}^\eps(x, y) &= O(\eps)
% \end{align*}
% \[ \left| \int \int y \cdot (y-x) k^\eps_\mu(x, y) d\mu(x) d\mu(y) \right |, \ \ 
% \int \|y-x\|^2 d\pi_{\mu, \mu}^\eps(x, y) , \ \ 
% \int \|y- T_\mu^\eps(x)\|^2 d\pi_{\mu, \mu}^\eps(x, y) \]
% are all $O(\eps)$ as $\eps \to 0^+.$
    \end{enumerate}
\end{lemma}
(\ref{eq:upper-bound-grad-f}) is precisely \cite[Lemma 1]{pmlr-v162-pooladian22a}, and the other statements were shown via Cauchy-Schwarz and other standard inequalities in the process of proving \cite[Proposition 3.3]{mordant2026convergence}.
By adapting the proof of \cite[Lemma 1]{pmlr-v162-pooladian22a}, we additionally obtain the following bound:
\begin{lemma}
\label{lemma:4th-power-bound}
    Assume $\mu$ is as in Assumption \ref{assump:mu-v}. Let
    \[ D\vc = \sup_{x, y \in  \supp \mu} \|y-x\| \]
    denote the diameter of $\supp \mu$, and let $K = \frac{1}{2D^2}.$
    Then for all $\eps >0,$
    \[ \int \|y-x\|^4 d\pi_{\mu, \mu}^\eps(x, y) \leq \eps^2 \left( \frac{I(\mu)}{4K} + 2^{d/2}(3 d ) \right). \]
    % $\int \|y-x\|^4 d\pi_{\mu, \mu}^\eps(x, y) = O(\eps^2)$ as $\eps \to 0^+.$
\end{lemma}

\begin{proof}
Let us test using the function
\[ \chi(x, y) = \begin{cases}
    \frac{K}{\eps} \|y-x\|^4  \ &\text{ if } x, y \in \supp \mu \\
    0 \ &\text{ otherwise}
\end{cases}. \]
Since $e^t -1 \leq  te^t$ for all $t \geq 0$, we obtain
\begin{align*}
\exp \left( \frac{K \|y-x\|^4}{\eps} \right) -1 &\leq \frac{K\|y-x\|^4}{\eps} \exp \left( \frac{K\|y-x\|^4}{\eps} \right) \\
&\leq \frac{K\|y-x\|^4}{\eps} \exp \left(\frac{ KD^2\|y-x\|^2}{\eps} \right) \\
&= \frac{K\|y-x\|^4}{\eps} \exp \left(\frac{ \|y-x\|^2}{2\eps} \right)
\end{align*}
for all $x, y \in \supp \mu$. Therefore, we have
\begin{align*}
    \int  \int \left( \exp \left( \chi(x, y) \right) - 1 \right) p^\eps_x(y) dy d\mu(x) &\leq \frac{K}{\eps} \int \int \|y-x\|^4 \exp \left( \frac{\|y-x\|^2}{2\eps} \right)p^\eps_x(y) dy d\mu(x) \\
    &= \frac{K Z_{2\eps}}{\eps Z_\eps} \int \int \|y-x\|^4 p^{2\eps}_x(y) dy d\mu(x) \\
    &= K 2^{d/2}(3d\eps)
\end{align*}
where we recall that $Z_\eps \vc= (\pi \eps)^{d/2}$ and that the fourth moment of $\mathcal{N}(0, \eps)$ is $3\eps^2$. Then (\ref{eq:upper-bound-w-fi}) and (\ref{eq:fisher-info-upper-bound}) imply that
\[ \int \chi d\pi_{\mu, \mu}^\eps = \frac{K}{\eps}\int \|y-x\|^4 d\pi_{\mu, \mu}^\eps(x, y) \leq \frac{\eps}{4}I(\mu) + K 2^{d/2}(3d\eps). \]
The lemma statement follows upon rearranging.
\end{proof}

\begin{remark}
Recalling that $d\pi^\eps_{\mu, \mu}(x, y) = k_{\mu}^\eps(x, y) d\mu(y)d\mu(x)$, we can view (\ref{eq:upper-bound-w-fi}) as a way of comparing $k_{\mu}^\eps(x, y) d\mu(y)$ with the Gaussian $\mathcal{N}(x, \frac{\eps}{2}I)$ for $x \in \supp \mu$. This is reminiscent of work from Pal \cite{pal2024difference} and more recently Cardoso-Perell\'o et al. \cite{cardoso2026sharp}, although there a Gaussian approximation is used to prove
\[ \lim_{\eps \to 0^+} \frac{\mathrm{OT}_\eps(\mu, \nu) - W_2(\mu, \nu)^2}{\eps} + \log Z_\eps + \frac{\mathrm{Ent}(\mu) + \mathrm{Ent}(\nu)}{2} = 0 \]
for $\mu, \nu$ with mild regularity conditions. In particular, they do not require the Fisher information integrated along the Wasserstein geodesic from $\mu$ to $\nu$ to be finite, so one cannot directly apply the bound obtained from the dynamical formulation of EOT, as in \cite{conforti2021formula, chizat2020faster} (i.e., (\ref{eq:fisher-info-upper-bound}) when $\mu = \nu$). 

Additionally, from \cite{lavenant2025riemannian, mordant2024entropic}, one expects $\exp(f_{\mu, \mu}^\eps/\eps) \sim (\pi \eps)^{-d/4} \rho^{-1/2}$, which also provides an informal argument for why $k_{\mu}^\eps(x, y) d\mu(y)$ should behave like $p^\eps_x(y)dy$ for small $\eps.$
\end{remark}

\subsection{Convergence of $g^\eps_\mu(\dot{\mu}, \dot{\mu})$ as $\eps \to 0^+$}
\label{subsec:g-mu-convergence}
% To prove \cref{thm:convergence}, 
% Under Assumption \ref{assump:mu-v}, 
In this section, we will prove \cref{thm:g-mu-convergence}. 
% Throughout this subsection, we write $a \lesssim b$ if there exists $C > 0$, which can be expressed in terms of the dimension $d$,
% \[
% C_1 \vc = \max_{x \in \R^d} \left\| \nabla \varphi(x) \right\|, \quad C_2 \vc = \max_{x \in \R^d} \left\| \nabla^2 \varphi(x) \right\|_F,
% \]
% such that $a \leq Cb$.
The main challenge for proving \cref{thm:g-mu-convergence} is handling the inverse of $I- (K_\mu^\eps)^2$, which appears in (\ref{eq:thm3}).
 As in \cite{mordant2026convergence}, the key observation is that $h^\eps = \frac{\eps}{2} H_\mu^\eps [\dot{\mu}]$ can be written as the divergence of a particular $F^\eps \in V^\eps$.
% $\dive_\mu^\eps F^\eps$ for 
% \[F^\eps(x, y) \vc = a^\eps(y, x) - a^\eps(x, y), \quad a^\eps(x, y) \vc = (y - T_\mu^\eps(x)) \cdot v(x).\] 
\begin{lemma}
\label{lemma:h-eps-divergence}
    Under Assumption \ref{assump:mu-v}, $h^\eps = \frac{\eps}{2} H_\mu^\eps [\dot{\mu}]$ satisfies $h^\eps = \dive_\mu^\eps F^\eps$, where $F^\eps \in V^\eps$ is given by
    % \[ h^\eps = \dive_\mu^\eps F^\eps, \quad F^\eps(x, y) \vc = a^\eps(y, x) - a^\eps(x, y) \]
    \[ F^\eps(x, y) \vc = a^\eps(y, x) - a^\eps(x, y) \]
    and we recall that $a^\eps(x, y) \vc = (y - T_\mu^\eps(x)) \cdot v(x) = (y - T_\mu^\eps(x)) \cdot \nabla \varphi(x)$.
\end{lemma}
\begin{proof}
% The first proof is a straightforward computation, as in \cite{mordant2026convergence}: 
Per \cref{lemma:decomp-general},
    \begin{align*}
        h^\eps(x) &\vc = \frac{\eps}{2} H_\mu^\eps [\dot{\mu}](x) \\
        &= \int k^\eps_\mu(x, y) (x - T^\eps_{\mu}(y)) \cdot v(y) d\mu(y) \\ 
        &= \int k^\eps_\mu(x, y) \left( (x - T^\eps_{\mu}(y)) \cdot v(y) - (y - T_\mu^\eps(x)) \cdot v(x)   \right)d\mu(y) \\
        &= \dive_\mu^\eps F^\eps (x),
    \end{align*}
    where the third line follows from $T_\mu^\eps(x) = \int y k_\mu^\eps(x, y) d\mu(y)$ and the last line from the definitions of $a^\eps(x, y) \vc = (y - T_\mu^\eps(x)) \cdot v(x)$ and $F^\eps$. 
%     The second proof, although longer, provides a bit more clarity as to why $h^\eps$ can be written this way.
%     Almost by definition, 
%     \[ \frac{2}{\eps} h^\eps(y) = H_\mu^\eps[\dot{\mu}](y)  = \langle \dot{\mu}, \kk_\mu^\eps(\cdot, y) \rangle\] is the Riesz representative of $\dot{\mu}$ in the RKHS $\mathcal{H}_\mu^\eps$ with kernel $k_\mu^\eps$ (see \cite[Section 4.1]{lavenant2025riemannian} for more details).
%     By a similar argument, one obtains
%     \[ \langle K_\mu^\eps [\psi], \phi \rangle_{\mathcal{H}_\mu^\eps} = \langle \psi, \phi \rangle_{L^2(\mu)} \]
% for each $\psi, \phi \in \mathcal{H}_\mu^\eps$ \cite[Eq. 4.3]{lavenant2025riemannian}, so that
% \begin{align*}
%     \langle H_\mu^\eps [\dot{\mu}], \psi \rangle_{L^2(\mu)} &= \langle H_\mu^\eps [\dot{\mu}], K_\mu^\eps [\psi] \rangle_{\mathcal{H}_\mu^\eps} \\
%     &= \langle \dot{\mu}, K_\mu^\eps [\psi] \rangle \\
%     &= \int \nabla \varphi \cdot \nabla (K_\mu^\eps [\psi]) d\mu
% \end{align*}
% for any $\psi \in \mathcal{H}_\mu^\eps$. Recall the definitions
% \[ K_\mu^\eps[\psi](y) \vc =  \int \psi(x) \kk_\mu^\eps(x, y) d\mu(x), \quad k_\mu^\eps(x, y) \vc = \exp \left( \frac{f_{\mu, \mu}^\eps(x) + f_{\mu,\mu}^\eps(y) - \|x-y\|^2}{\eps} \right) \]
% so that the gradient of $K_\mu^\eps[\psi]$ is given by
\end{proof}
\cref{lemma:h-eps-divergence} is crucial because it will allow us 
% to handle the (pseudo)-inverse of $\L_\mu^\eps = I - K_\mu^\eps$ which appears in the expression (\ref{eq:decomp}) for $g_\mu^\eps$. More specifically, it will allow us 
to use statement (iii) in \cref{lemma:grad-div-prop}.
% if $(I - K^\eps_\mu) u = \mathcal{L}_\mu^\eps u = \dive_\mu^\eps G$ for $G \in V^\eps$, then 
% \[\|\grad \ u\|_{L^2(\widetilde{\mu}^\eps)} \leq \|G\|_{L^2(\widetilde{\mu}^\eps)}. \]
In such a way, we will be able to prove (\ref{eq:thm3}) in \cref{thm:g-mu-convergence}, namely
\[
\left| \frac{2}{\eps} \langle h^\eps, K_\mu^\eps (I- (K_\mu^\eps)^2)^{-1} h^\eps \rangle_{L^2(\mu)/\R} - \frac{4}{\eps} \mathcal{E}_\mu^\eps(\varphi) \right| = O\left( \eps^{1/2} \right),
\]
without controlling the operator norm of $(I - K_\mu^\eps)^{-1}$ (equivalently, spectral gap of $\mathcal{L}_\mu^\eps$).
We briefly remark that dealing with the (pseudo-)inverse of $I - K_\mu^\eps$ is the main challenge here, as $(I + K_\mu^\eps)^{-1}$ can be controlled using the eigendecomposition of $K_\mu^\eps$.
\begin{remark}[The eigendecomposition of $K_\mu^\eps$]
\label{rmk:eigendecomp}
% It is straightforward to check that $K_\mu^\eps \colon L^2(\mu) \to L^2(\mu)$ is self-adjoint.
We recall from \cite{lavenant2025riemannian} that $K_\mu^\eps \colon \mathcal{H}_\mu^\eps \to \mathcal{H}_\mu^\eps$ is a compact, self-adjoint operator whose eigenvalues lie in $[0, 1]$, where the eigenvalue 1 has multiplicity 1.

We will use the fact that $K_\mu^\eps$, as an operator from $L^2(\mu)$ to itself, also has eigenvalues in $[0, 1]$, with the eigenvalue 1 having multiplicity 1. Indeed, suppose $\{\psi_i\}_{i \in \N}$ is a complete orthonormal basis of eigenfunctions of $K_\mu^\eps$ in $\mathcal{H}_\mu^\eps$, and let $\{\lambda_i\}_{i \in \N}$ denote the corresponding eigenvalues. (We have a countable basis because $\mathcal{H}_\mu^\eps$ is separable; this follows from $\mathcal{H}_\mu^\eps \subset C(\X)$ and \cite[Theorem 15]{berlinet2011reproducing}.) Since
\[\langle K_\mu^\eps[\phi], \psi \rangle_{\mathcal{H}_\mu^\eps} = \langle \phi, \psi \rangle_{L^2(\mu)}\]
for all $\phi, \psi \in \mathcal{H}_\mu^\eps$ \cite[Eq. 4.3]{lavenant2025riemannian}, we have
\[  \langle \psi_i, \psi_j \rangle_{L^2(\mu)} = \langle K_\mu^\eps[\psi_i], \psi_j \rangle_{\mathcal{H}_\mu^\eps} = \lambda_i \langle \psi_i, \psi_j \rangle_{\mathcal{H}_\mu^\eps} \]
for all $i, j \in \N$.
Therefore, for each $i \in \N$, either $\lambda_i= \|\psi_i\|^2_{L^2(\mu)}$ is strictly positive, or $\psi_i$ is equivalent to 0 in $L^2(\mu).$

Since $\mathcal{H}_\mu^\eps$ is dense in $C(\X)$ (see \cite[Appendix B]{lavenant2025riemannian}), which itself is dense in $L^2(\mu)$,
$\{\psi_i/\sqrt{\lambda_i}\}_{i \in \N, \lambda_i > 0}$ is a complete orthonormal basis for $L^2(\mu).$ In particular, $(I + K_\mu^\eps)^{-1}$ is well-defined on $L^2(\mu)$ and $(I - K_\mu^\eps)^{-1}$ is well-defined on $L^2(\mu)/\R$.
\end{remark}
% We now prove \cref{lemma:h-eps-divergence}.
We break the proof of (\ref{eq:thm3}) down into Lemmas \ref{lemma:3-1} and \ref{lemma:3-2}. 
\begin{lemma}
\label{lemma:3-1}
    Under Assumption \ref{assump:mu-v}, as $\eps \to 0^+$,
    \[ \left| \langle h^\eps, K_\mu^\eps (I- (K_\mu^\eps)^2)^{-1} h^\eps \rangle_{L^2(\mu)/\R} - 4\langle  \mathcal{L}_\mu^\eps \varphi,K^\eps_\mu (I + K^\eps_\mu)^{-1}   \varphi \rangle_{L^2(\mu)} \right| = O(\eps^{3/2}).  \]
\end{lemma}
In \cref{lemma:3-2}, we will show that 
 \[ \left| 2 \mathcal{E}_\mu^\eps(\varphi) - 4\langle  \mathcal{L}_\mu^\eps \varphi,K^\eps_\mu (I + K^\eps_\mu)^{-1}   \varphi \rangle_{L^2(\mu)} \right| = O(\eps^2), \]
which will complete the proof of (\ref{eq:thm3}).
% We first observe that
% \begin{equation}
% \label{eq:energy-diff}
%      \langle h^\eps, K_\mu^\eps (I- (K_\mu^\eps)^2)^{-1} h^\eps \rangle_{L^2(\mu)/\R} - 4\langle  \mathcal{L}_\mu^\eps \varphi,K^\eps_\mu (I + K^\eps_\mu)^{-1}   \varphi \rangle_{L^2(\mu)} = O(\eps^{3/2}),
% \end{equation}
% and then we will show that
% \begin{equation}
% \label{eq:lemma-2}
%     \int \|\varphi(x) - \varphi(y)\|^2 d\pi_{\mu, \mu}^\eps(x, y)= -\int a^\eps(x, y) a^\eps(y, x) d\pi_{\mu, \mu}^\eps(x, y) + O(\eps^{3/2}),
% \end{equation}
% \begin{equation}
% \label{eq:lemma-3}
%      \int \|\varphi(x) - \varphi(y)\|^2 d\pi_{\mu, \mu}^\eps(x, y) = 4\langle  \mathcal{L}_\mu^\eps \varphi,K^\eps_\mu (I + K^\eps_\mu)^{-1}   \varphi \rangle_{L^2(\lomega, \mu)} + O(\eps^{2}).
% \end{equation}

\begin{remark}
Roughly speaking, for small $\eps > 0$, one expects $a^\eps(x, y) = (y - T_\mu^\eps(x)) \cdot \nabla \varphi(x)$ to approximate $(y-x) \cdot \nabla \varphi(x)$, which itself is a first-order Taylor approximation of $\varphi(y) - \varphi(x).$ More concretely, we will bound the $L^2(\widetilde{\mu}^\eps)$-norm between
\[  F^\eps(x, y) \vc = a^\eps(y,x) - a^\eps(x, y) \]
and $-2 \ \grad  \varphi$.
Since $h^\eps = \dive_\mu^\eps F^\eps$, we can then use a variational argument via \cref{lemma:grad-div-prop} to prove the bound in \cref{lemma:3-1}.
\end{remark}
% we make the guess that $2\varphi$ approximates the solution to $(I - K_\mu^\eps)u =\L_\mu^\eps u = -\dive_\mu^\eps (\grad \ u) = h^\eps$ in an appropriate sense.

\begin{proof}
    Identify $L^2(\mu)/\R$ with the subspace in $L^2(\mu)$ orthogonal to the constant function $\ind_{\X},$ (i.e., $\ind_{\X}(x) = 1$ for all $x \in \X$), and let 
    \[u^\eps \vc= (I - K_\mu^\eps)^{-1}h^\eps = (\mathcal{L}_\mu^\eps)^{-1}h^\eps \in L^2(\mu)/\R.\] 
    Therefore the lemma statement can be written as
        \[
    \langle  u^\eps, K^\eps_\mu (I + K^\eps_\mu)^{-1} \mathcal{L}_\mu^\eps u^\eps\rangle_{L^2(\mu)} - 4\langle  \varphi,K^\eps_\mu (I + K^\eps_\mu)^{-1}\mathcal{L}_\mu^\eps   \varphi \rangle_{L^2(\mu)} = O(\eps^{3/2}),
    \]
    or equivalently,
    \[ \langle (2\varphi + u^\eps),K^\eps_\mu (I + K^\eps_\mu)^{-1}\mathcal{L}_\mu^\eps (2 \varphi - u^\eps)  \rangle_{L^2(\mu)} = O(\eps^{3/2}). \]
    We will show that in fact
    \begin{equation}
        \label{eq:1}
        \langle (2\varphi - u^\eps),K^\eps_\mu (I + K^\eps_\mu)^{-1}\mathcal{L}_\mu^\eps (2 \varphi - u^\eps)  \rangle_{L^2(\mu)} = O(\eps^2),
    \end{equation}
    \begin{equation}
        \label{eq:2}
        \langle u^\eps, K^\eps_\mu (I + K^\eps_\mu)^{-1}\mathcal{L}_\mu^\eps (2 \varphi - u^\eps)  \rangle_{L^2(\mu)} = O(\eps^{3/2}).
    \end{equation}
    % \begin{equation}
    % \label{eq:equiv}
    % \langle u, \mathcal{L}_\mu^\eps u\rangle_{L^2(\lomega, \mu)} - \left\| \grad \ (2\varphi) \right\|_{L^2(\lomega, \widetilde{\mu}^\eps)}^2 = \langle u, \mathcal{L}_\mu^\eps u\rangle - \langle (2\varphi), \mathcal{L}_\mu^\eps (2\varphi)\rangle = O(\eps^{3/2}). 
    % \end{equation}
    % To this end, the key observation, similar to \cite{mordant2026convergence}, is that $\L_\mu^\eps u = h^\eps$ can be written as $\dive_\mu^\eps F^\eps$ for \[F^\eps(x, y) \vc = a^\eps(y, x) - a^\eps(x, y),\] after which we can use that $\grad \ u$ has the smallest $L^2(\widetilde\mu^\eps)$-norm out of $G \in V$ satisfying $\dive_\mu^\eps G = \mathcal{L}_\mu^\eps u$ (see \cref{lemma:grad-div-prop}).
    % Indeed, per \cref{lemma:decomp-general},
    % \begin{align*}
    %     h^\eps(x) &\vc = \frac{\eps}{2} H_\mu^\eps [\dot{\mu}](x) \\
    %     &= \int k^\eps_\mu(x, y) (x - T^\eps_{\mu}(y)) \cdot v(y) d\mu(y) \\ 
    %     &= \int k^\eps_\mu(x, y) \left( (x - T^\eps_{\mu}(y)) \cdot v(y) - (y - T_\mu^\eps(x)) \cdot v(x)   \right)d\mu(y) \\
    %     &= \dive_\mu^\eps F^\eps (x),
    % \end{align*}
    % where the third line follows from $T_\mu^\eps(x) = \int y k_\mu^\eps(x, y) d\mu(y)$ and the last line from the definitions of $a^\eps(x, y) \vc = (y - T_\mu^\eps(x)) \cdot v(x)$ and $F^\eps$.  
   We first prove (\ref{eq:1}).
   Using the eigendecomposition for $K_\mu^\eps \colon L^2(\mu) \to L^2(\mu)$ from \cref{rmk:eigendecomp} (specifically, that all of its eigenvalues lie in $[0, 1]$), we have 
    \begin{align*}
    \left|\langle (2\varphi - u^\eps),K^\eps_\mu (I + K^\eps_\mu)^{-1}\mathcal{L}_\mu^\eps (2 \varphi - u^\eps)  \rangle_{L^2(\mu)} \right| &\leq 
    \frac{1}{2}\left|\langle (2 \varphi - u^\eps), \L_\mu^\eps (2 \varphi - u^\eps)  \rangle_{L^2(\mu)} \right|\\ &= \frac{1}{2} \left\|  \grad  (2\varphi - u^\eps) \right\|^2_{L^2( \widetilde{\mu}^\eps)}.
    % &\leq \frac{1}{2}\left\| 2 \ \grad \ \varphi + F^\eps \right\|^2_{L^2( \widetilde{\mu}^\eps)}
    \end{align*}
    By \cref{lemma:h-eps-divergence},
    \[ \dive_\mu^\eps (2 \ \grad  \varphi + F^\eps) = h^\eps -2\L_\mu^\eps \varphi = \L_\mu^\eps(u^\eps - 2 \varphi ),  \]
    % where we recall that $F^\eps(x, y) = a^\eps(y, x) - a^\eps(x, y)$ and $a^\eps(x, y) \vc = (y - T_\mu^\eps(x)) \cdot \nabla \varphi(x)$, 
    so that 
    \[  \left\|  \grad  (2\varphi - u^\eps) \right\|^2_{L^2( \widetilde{\mu}^\eps)} \leq \left\| 2 \ \grad  \varphi + F^\eps \right\|^2_{L^2( \widetilde{\mu}^\eps)} \]
    by \cref{lemma:grad-div-prop}.
    Now we proceed with bounding $\left\| 2 \ \grad  \varphi + F^\eps \right\|^2_{L^2( \widetilde{\mu}^\eps)}$.
    % , where we recall that $F^\eps(x, y) = a^\eps(y, x) - a^\eps(x, y)$ and $a^\eps(x, y) = (y - T_\mu^\eps(x)) \cdot \nabla \varphi(x)$. 
    To this end, observe that for all $x, y \in \X$,
    % \begin{align}
    % \label{eq:grad-varphi-a-eps}
    % \begin{split}
    %     \grad \ \varphi (x, y) - a^\eps(x, y)  &=  \varphi(y) - \varphi(x) - (y - T_\mu^\eps(x)) \cdot \nabla \varphi(x) \\
    %     &= \varphi(y) - \varphi(x) - (y - x) \cdot \nabla \varphi(x) - (x- T_\mu^\eps(x)) \cdot \nabla \varphi(x)\\
    %     \grad \ \varphi (x, y) + a^\eps(y, x) &= \varphi(y) - \varphi(x) + (x - T_\mu^\eps(y)) \cdot \nabla \varphi(y) \\
    %     &= \varphi(y) - \varphi(x) + (x - y) \cdot \nabla \varphi(y) + (y - T_\mu^\eps(y)) \cdot \nabla \varphi(y).
    %     \end{split}
    % \end{align}
    \begin{align}
    \label{eq:grad-varphi-a-eps}
    \begin{split}
        \grad  \varphi (x, y) &= a^\eps(x, y) + \left( \varphi(y) - \varphi(x) - (y-x) \cdot \nabla \varphi(x) \right) - \left( (x - T_\mu^\eps(x)) \cdot \nabla \varphi(x) \right)\\
        &= a^\eps(x, y) + D_\varphi(y, x) - a^\eps(x, x),
        \end{split}
    \end{align}
    and similarly,
    \[ \grad  \varphi (x, y)  = -a^\eps(y, x) -D_\varphi(x, y) + a^\eps(y, y). \]
    % where $R_1$ and $R_2$ are given by
    % \begin{align*}
    % R_1(x, y) &\vc = \varphi(y) - \varphi(x) - (y-x) \cdot \nabla \varphi(x), \\ R_2(x) &\vc = (x- T_\mu^\eps(x)) \cdot \nabla \varphi(x).
    % \end{align*}
    There exists $C > 0$, from bounding the derivatives of $\varphi$ of order $1$ and $2$, such that
    \[ \left| D_\varphi(x, y) \right| \leq C\|x-y\|^2, \quad \left| a^\eps(x, x) \right| \leq C\|x-T_\mu^\eps(x)\| \]
    %  Since the second derivatives of $\varphi$ can be uniformly bounded, there exists $C > 0$ such that 
    % \[ \left|\varphi(y) - \varphi(x) - (y - x) \cdot \nabla \varphi(x) \right| \leq C\|y-x\|^2\] 
    % % \[ \left| \varphi(y) - \varphi(x) + (x - y) \cdot \nabla \varphi(y) \right| \leq C\|y-x\|^2\]
    % for all $x, y \in \lomega$, so that for $C' = \sup_{x\in \lomega} \|\nabla \varphi(x)\|,$
    for all $x, y \in \X$, so that
    \begin{align*}
        \int \left| \grad  \varphi (x, y) - a^\eps(x, y) \right|^2 d\widetilde{\mu}^\eps(x, y) &\leq 2C^2 \int \left(  \|y-x\|^4 +\left\|x- T_\mu^\eps(x)\right\|^2 \right)d\widetilde{\mu}^\eps(x, y) \\
        &= O(\eps^2)
    \end{align*}
    upon recalling from (\ref{eq:def-tilde-mu-eps}) that $\widetilde{\mu}^\eps = \frac{1}{2}\pi_{\mu, \mu}^\eps$ and applying \cref{lemma:old-error-bounds} and \cref{lemma:4th-power-bound}. By the same argument, \[\int \left| \grad  \varphi (x, y) + a^\eps(y, x) \right|^2 d\widetilde{\mu}^\eps(x, y) = O(\eps^2),\] so that altogether
    \[ \left\| 2 \ \grad  \varphi + F^\eps \right\|^2_{L^2(\widetilde{\mu}^\eps)} = O(\eps^2), \]
    proving (\ref{eq:1}).
    
    We now prove (\ref{eq:2}). From Cauchy-Schwarz, one obtains
    \[  \left|\langle K^\eps_\mu (I + K^\eps_\mu)^{-1} u^\eps, \mathcal{L}_\mu^\eps (2 \varphi - u^\eps)  \rangle_{L^2(\mu)} \right| \leq \left \| \grad   K^\eps_\mu (I + K^\eps_\mu)^{-1} u^\eps  \right\|_{L^2(\widetilde{\mu}^\eps)} \left \| \grad   (2 \varphi - u^\eps) \right\|_{L^2(\widetilde{\mu}^\eps)}. \]
    We have already established that
    \[ \left\| \grad   (2 \varphi - u^\eps) \right\|_{L^2(\widetilde{\mu}^\eps)} \leq \left\| 2 \ \grad  \varphi + F^\eps \right\|_{L^2( \widetilde{\mu}^\eps)} \]
    and the right-hand side is $O(\eps),$ so it remains to show that $\left \| \grad   K^\eps_\mu (I + K^\eps_\mu)^{-1} u^\eps  \right\|_{L^2(\widetilde{\mu}^\eps)}$ is $O(\eps^{1/2}).$ 
    % \begin{align*}
    %     \left|\langle u, \L_\mu^\eps (2 \varphi - u) \rangle_{L^2(\lomega \times \lomega, \widetilde{\mu}^\eps)} \right| &\leq \left \|  \grad \ u \right\|_{L^2(\lomega \times \lomega, \widetilde{\mu}^\eps)} \left\| \grad \ (2\varphi - u) \right\|_{L^2(\lomega \times \lomega, \widetilde{\mu}^\eps)} \\
    %     &\leq \left \|  F^\eps \right\|_{L^2(\lomega \times \lomega, \widetilde{\mu}^\eps)} \left\| 2 \ \grad \ \varphi  + F^\eps \right\|_{L^2(\lomega \times \lomega, \widetilde{\mu}^\eps)}.
    % \end{align*}
    This follows from
    \begin{align*}
        \left \| \grad   K^\eps_\mu (I + K^\eps_\mu)^{-1} u^\eps  \right\|_{L^2(\widetilde{\mu}^\eps)}^2 &= \langle  K^\eps_\mu (I + K^\eps_\mu)^{-1} u^\eps, \L_\mu^\eps K^\eps_\mu (I + K^\eps_\mu)^{-1} u^\eps \rangle_{L^2(\mu)} \\
        &\leq \frac{1}{4}\langle u^\eps, \L_\mu^\eps u^\eps \rangle_{L^2(\mu)} \\
        &= \frac{1}{4} \|\grad  u^\eps \|^2_{L^2(\widetilde{\mu}^\eps)}.
        % &\leq \frac{1}{4} \|F^\eps\|^2_{L^2(\widetilde{\mu}^\eps)},
    \end{align*}
    where we again use that the eigenvalues of $K^\eps_\mu$ lie in $[0, 1]$.
Since 
$\dive_\mu^\eps F^\eps  = h^\eps = \mathcal{L}_\mu^\eps u^\eps$
by \cref{lemma:h-eps-divergence}, we have
\[ \|\grad  u^\eps \|^2_{L^2(\widetilde{\mu}^\eps)} \leq  \|F^\eps\|^2_{L^2(\widetilde{\mu}^\eps)} \]    by \cref{lemma:grad-div-prop},
    and we can conclude since
    \begin{align*}
        \left \|  F^\eps \right\|_{L^2( \widetilde{\mu}^\eps)}^2 &= \frac{1}{2} \int \left| (x - T^\eps_{\mu}(y)) \cdot v(y) - (y - T_\mu^\eps(x)) \cdot v(x) \right|^2 d \pi_{\mu, \mu}^\eps(x, y) = O(\eps)
    \end{align*}
    by \cref{lemma:old-error-bounds}. 
    % we have
    % \[ \left|\langle u, \L_\mu^\eps (2 \varphi - u) \rangle_{L^2(\lomega \times \lomega, \widetilde{\mu}^\eps)} \right| = O(\eps^{3/2}), \]
    % which, combined with (\ref{eq:energy-eps-2}), gives us (\ref{eq:equiv}) (and hence the lemma statement):
    % \[ \langle u, \mathcal{L}_\mu^\eps u\rangle_{L^2(\lomega, \mu)} - \left\| \grad \ (2\varphi) \right\|_{L^2(\lomega, \widetilde{\mu}^\eps)}^2 = \langle u, \mathcal{L}_\mu^\eps u\rangle - \langle (2\varphi), \mathcal{L}_\mu^\eps (2\varphi)\rangle = O(\eps^{3/2}).  \]
    % $F^\eps(x, y) \vc = a^\eps(y, x) - a^\eps(x, y)$ and
    % Since $F^\eps(x, y) \vc = a^\eps(y, x) - a^\eps(x, y)$, we obtain
    % \small
    % \begin{align*}
    %     \left\| 2 \ \grad \ \varphi + F^\eps \right\|^2_{L^2(\lomega \times \lomega, \widetilde{\mu}^\eps)} &\leq  2\int \left| \grad \varphi - a^\eps(x, y) \right|^2 d\widetilde{\mu}^\eps(x, y) + 2\int \left| \grad \varphi + a^\eps(y, x) \right|^2 d\widetilde{\mu}^\eps(x, y)
    %     % &\leq \int 2C\|x-y\|^4 + \left\| (x- T_\mu^\eps(x)) \cdot \nabla \varphi(x) \right\|^2 + \left \| (y - T_\mu^\eps(y)) \cdot \nabla \varphi(y)\right\|^2d\widetilde{\mu}^\eps(x, y)
    % \end{align*}
    % \normalsize
    
    % \begin{align*}
    %     2 \grad \ \varphi + F^\eps  &=  2(\varphi(y) - \varphi(x)) + a^\eps(y, x) - a^\eps(x, y) \\
    %     &=  2(\varphi(y) - \varphi(x)) + (x - T_\mu^\eps(y)) \cdot v(y) - (y - T_\mu^\eps(x)) \cdot v(x) 
    % \end{align*}
\end{proof}
% Let us now discuss \cref{lemma:3-2}.
We now finish the proof of (\ref{eq:thm3}) by relating $2\langle  \mathcal{L}_\mu^\eps \varphi, K^\eps_\mu (I + K^\eps_\mu)^{-1}   \varphi \rangle_{L^2(\mu)}$ to the Dirichlet form $\mathcal{E}_\mu^\eps(\varphi)$.
As an informal argument from \cite{lavenant2025riemannian} suggests that 
\begin{equation}
\label{eq:k-mu-density-case}
\L_\mu^\eps \varphi =
\varphi - K_\mu^\eps[\varphi] = \frac{\eps}{4} \left( \Delta \varphi - \nabla \log \rho \cdot \nabla \varphi \right) + o(\eps),
\end{equation}
one may expect $2 K^\eps_\mu (I + K^\eps_\mu)^{-1}$ to approximate the identity and for $2\langle  \mathcal{L}_\mu^\eps \varphi, K^\eps_\mu (I + K^\eps_\mu)^{-1}   \varphi \rangle_{L^2(\mu)}$ to approximate the Dirichlet form $\mathcal{E}_\mu^\eps(\varphi)$ as $\eps \to 0^+$. This is indeed true, with an $O(\eps^2)$ error:
\begin{lemma}
\label{lemma:3-2}
    Under Assumption \ref{assump:mu-v}, as $\eps \to 0^+$,
    \[ \left|  \mathcal{E}_\mu^\eps(\varphi) - 2\langle  \mathcal{L}_\mu^\eps \varphi, K^\eps_\mu (I + K^\eps_\mu)^{-1}   \varphi \rangle_{L^2(\mu)} \right| = O(\eps^2). \]
\end{lemma}
\begin{proof}
    By the definition of $\mathcal{E}_\mu^\eps$, it suffices to prove
    \begin{equation}
    \label{eq:suff-1}
    \langle \L_\mu^\eps \varphi, (I - 2 K_\mu^\eps (I + K_\mu^\eps)^{-1}) \varphi \rangle_{L^2(\mu)} = O(\eps^{2}). 
    \end{equation}
    From \cref{rmk:eigendecomp}, there exists an orthonormal eigenbasis $\{\psi_i\}_{i \in \Z_{\geq 0}}$ of $K_\mu^\eps \colon L^2(\mu) \to L^2(\mu)$ with corresponding eigenvalues $\{\lambda_i\}_{i \in \Z_{\geq 0}}$ satisfying $\lambda_0 = 1$ and $\lambda_i \in (0, 1)$ for all $i \geq 1.$
    Expanding the left-hand side of (\ref{eq:suff-1}) in this eigenbasis, we have, for $c_i \vc = \left| \langle \varphi, \psi_i \rangle_{L^2(\mu)} \right|$,
    \begin{align*}
        \langle \L_\mu^\eps \varphi, (I - 2 K_\mu^\eps (I + K_\mu^\eps)^{-1}) \varphi \rangle_{L^2(\mu)} &= \sum_{i \in \Z_{\geq 0}} (1-\lambda_i) \left(1 - \frac{2 \lambda_i}{1 + \lambda_i} \right) c_i^2 \\
        &\leq \sum_{i \in \Z_{\geq 0}} (1-\lambda_i)^2 c_i^2 \\
        &= \left\| \L_\mu^\eps \varphi \right\|_{L^2(\mu)}^2.
    \end{align*}
    The first line shows that $\langle \L_\mu^\eps \varphi, (I - 2 K_\mu^\eps (I + K_\mu^\eps)^{-1}) \varphi \rangle_{L^2(\mu)}$ is non-negative, so we can conclude upon showing that $\left\| \L_\mu^\eps \varphi \right\|_{L^2(\mu)}^2 = O(\eps^{2}).$ For this, we again use a Taylor expansion:
\begin{align*}
\L_\mu^\eps \varphi (x) &= \int k_\mu^\eps(x, y) \left( \varphi(x) - \varphi(y) \right) d\mu(y) \\
&= \int k_\mu^\eps(x, y) \left( \nabla \varphi(x) \cdot (x - y) -D_\varphi(y, x) \right) d\mu(y) \\
&= \nabla \varphi(x) \cdot \left( x - T_\mu^\eps(x) \right) - \int k_\mu^\eps (x, y) D_\varphi(y, x) d\mu(y),
\end{align*}
where we recall that $D_\varphi(y, x) = \varphi(y) - \varphi(x) - (y-x) \cdot \nabla \varphi(x)$.
% the remainder $R(x, y) \vc= \varphi(x) - \varphi(y) - \nabla \varphi(x) \cdot (x - y)$ can be bounded by
% \[ \left| R(x, y) \right| \leq C\|x-y\|^2 \]
% for some $C > 0$. 
Hence there exists $C > 0$ such that
\begin{align*}
    \left\| \L_\mu^\eps \varphi \right\|_{L^2(\mu)}^2 &\leq C \left( \int \|x- T_\mu^\eps(x)\|^2 d\mu(x) + \int \left(\int k_\mu^\eps (x, y) \|x-y\|^2 d\mu(y) \right)^2 d\mu(x) \right) \\
    &\leq C \left( \int \|x- T_\mu^\eps(x)\|^2 d\mu(x) + \int \int  \|x-y\|^4 k_\mu^\eps (x, y) d\mu(y)  d\mu(x) \right)
\end{align*}
where the second line follows from Jensen's inequality and is $O(\eps^2)$ by \cref{lemma:old-error-bounds} and \cref{lemma:4th-power-bound}.
\end{proof}

% Next, we prove (\ref{eq:lemma-2}). This follows from similar tools as \cref{lemma:energy-diff}.
% \begin{lemma}
%     Under Assumption \ref{assump:mu-v},
%     \[ 2\mathcal{E}_\mu^\eps(\varphi) = \int \|\varphi(x) - \varphi(y)\|^2 d\pi_{\mu, \mu}^\eps(x, y)= -\int a^\eps(x, y) a^\eps(y, x) d\pi_{\mu, \mu}^\eps(x, y) + O(\eps^{3/2}), \]
%     where we recall that $a^\eps(x, y) \vc = (y - T_\mu^\eps(x)) \cdot \nabla \varphi(x).$
% \end{lemma}
Last but not least, let us complete the proof of \cref{thm:g-mu-convergence}.
\begin{proof}[Proof of \cref{thm:g-mu-convergence}]
It remains to prove (\ref{eq:thm1}) and (\ref{eq:thm2}). 
To prove (\ref{eq:thm1}), observe that
\[ \widetilde{g}^\eps_\mu(\dot{\mu}, \dot{\mu}) \vc = \int \nabla \varphi(x)^\top \nabla \varphi(y) d\pi_{\mu, \mu}^\eps(x, y) = \int \|\nabla \varphi \|^2 d\mu - \frac{1}{2} \int \|\nabla \varphi(x) - \nabla \varphi (y)\|^2 d\pi_{\mu, \mu}^\eps(x, y), \]
and there exists $C > 0$ such that 
\[ \int \|\nabla \varphi(x) - \nabla \varphi (y)\|^2 d\pi_{\mu, \mu}^\eps(x, y) \leq C \int \|x-y\|^2 d\pi_{\mu, \mu}^\eps(x, y), \]
which is $O(\eps)$ as $\eps \to 0^+$ by \cref{lemma:old-error-bounds}.
To prove (\ref{eq:thm2}), recall from (\ref{eq:grad-varphi-a-eps}) that
    \[
        \grad  \varphi (x, y)  = a^\eps(x, y) + D_\varphi(y, x) - a^\eps(x, x) = -a^\eps(y, x) -D_\varphi(x, y) + a^\eps(y, y),
    \]
    where $D_\varphi$ is defined in (\ref{eq:d-varphi-def}).
    % where $R_1(x, y) \vc = \varphi(y) - \varphi(x) - (y-x) \cdot \nabla \varphi(x)$ and $R_2(x) \vc = (x- T_\mu^\eps(x)) \cdot \nabla \varphi(x).$
    % Moreover, there exists $C> 0$ such that
    % \[ \left| R_1(x, y) \right| \leq C\|x-y\|^2, \quad \left| R_2(x) \right| \leq C\|x-T_\mu^\eps(x)\|, \quad \left| a^\eps(x, y) \right| \leq C \| y - T_\mu^\eps(x) \| \]
    % for all $x, y \in \lomega$, so that
    % by 
    There exists $C > 0$ such that
    \begin{align*}
        \left|\int D_\varphi(y, x) a^\eps(y, x) d\pi_{\mu, \mu}^\eps(x, y) \right| &\leq C \left(\int \|x-y\|^4 d\pi_{\mu, \mu}^\eps(x, y) \right)^{1/2} \left( \int \| y - T_\mu^\eps(x)\|^2 d\pi_{\mu, \mu}^\eps(x, y) \right)^{1/2} 
        % &= O(\eps^{3/2})
    \end{align*}
    \begin{align*}
        \left| \int a^\eps(x, x) a^\eps(y, x) d\pi_{\mu, \mu}^\eps(x, y) \right| &\leq C \left( \int \| x- T_\mu^\eps(x) \|^2 d\mu(x)  \right)^{1/2} \left(  \int \| y - T_\mu^\eps(x)\|^2 d\pi_{\mu, \mu}^\eps(x, y) \right)^{1/2} 
        % &= O(\eps^{3/2})
    \end{align*}
    \begin{align*}
        \left| \int (D_\varphi(y, x) - a^\eps(x, x)) (-D_\varphi(x, y) + a^\eps(y, y))  d\pi_{\mu, \mu}^\eps(x, y) \right| &\leq C \int  \|x-y\|^4 + \|x-T_\mu^\eps(x)\|^2 d\pi_{\mu, \mu}^\eps(x, y),
        % &= O(\eps^2).
    \end{align*}
    again by bounding the first and second derivatives of $\varphi$ and Cauchy-Schwarz.
By \cref{lemma:old-error-bounds} and \cref{lemma:4th-power-bound}, the right-hand sides are $O(\eps^{3/2}), O(\eps^{3/2})$ and $O(\eps^2)$, respectively. Recalling that $\mathcal{E}_\mu^\eps(\varphi) \vc = \|\grad  \varphi\|^2_{L^2(\widetilde{\mu}^\eps)}$
    and $ \widetilde{\mu}^\eps \vc = \frac{1}{2}\pi_{\mu, \mu}^\eps$, we have that
    \[ \left| \frac{2}{\eps}  \int a^\eps(x, y) a^\eps(y, x) d\pi_{\mu, \mu}^\eps(x, y) + \frac{4}{\eps} \mathcal{E}_\mu^\eps(\varphi) \right| = \frac{2}{\eps} \left| \int a^\eps(x, y) a^\eps(y, x) + \left|\grad  \varphi(x, y)\right|^2 d\pi_{\mu, \mu}^\eps(x, y) \right| \]
    is $O \left( \eps^{1/2} \right)$ as $\eps \to 0^+$.
    % We can then conclude from expanding
    % \[ \int \|\grad \ \varphi \|^2 d\pi_{\mu, \mu}^\eps= \int \left( a^\eps(x, y) + R_1(x, y) + R_2(x) \right) \left( -a^\eps(y, x) -R_1(y, x) + R_2(y) \right) d\pi_{\mu, \mu}^\eps(x, y) \]
    % and collecting the error terms.
    % \normalsize
    % \begin{align*}
    %     \int a^\eps(x, y) a^\eps(y, x) d\pi_{\mu, \mu}^\eps(x, y) &= \int \left(  \grad \ \varphi(x, y) - R_1(x, y) - R_2(x) \right) \left( - \grad \ \varphi(x, y) - R_1(y, x) +R_2(y)  \right) d\pi_{\mu, \mu}^\eps(x, y)
    % \end{align*}
\end{proof}

\section{Convergence of the Dirichlet forms as $\eps \to 0^+$}
\label{sec:dirich}
The astute reader may have noticed that since we expect
\[ \L_\mu^\eps \varphi =
\varphi - K_\mu^\eps[\varphi] = \frac{\eps}{4} \left( \Delta \varphi - \nabla \log \rho \cdot \nabla \varphi \right) + o(\eps) \]
as $\eps \to 0^+$ from \cite{lavenant2025riemannian}, we should also expect
\[ \mathcal{E}_\mu^\eps(\varphi) = \langle \varphi, \L_\mu^\eps \varphi \rangle_{L^2(\mu)} = \frac{\eps}{4} \int \|\nabla \varphi\|^2 d\mu + o(\eps). \]
In fact, since 
\begin{equation}
\label{eq:h-eps-mu-decomp}
\frac{\eps}{2}\|H^\eps_\mu[\dot{\mu}]\|_{\mathcal{H}_\mu^\eps}^2 = \widetilde{g}^\eps_\mu(\dot{\mu}, \dot{\mu})  + \frac{2}{\eps}  \int a^\eps(x, y) a^\eps(y, x) d\pi_{\mu, \mu}^\eps(x, y)  
\end{equation}
(see \cref{lemma:decomp-general}) 
must be non-negative and 
\[
        \left| \widetilde{g}^\eps_\mu(\dot{\mu}, \dot{\mu}) - \int \| \nabla \varphi\|^2 d\mu \right| = O\left(\eps\right), \]
      \[  \left| \frac{2}{\eps}  \int a^\eps(x, y) a^\eps(y, x) d\pi_{\mu, \mu}^\eps(x, y) + \frac{4}{\eps} \mathcal{E}_\mu^\eps(\varphi) \right| = O \left( \eps^{1/2} \right) \]
      from \cref{thm:g-mu-convergence},
we immediately obtain the following:
\begin{proposition}
\label{prop:limsup}
    Under Assumption \ref{assump:mu-v},
    % \[ \liminf_{\eps \to 0^+} \int \|\nabla \varphi\|^2 d\mu - \frac{4}{\eps}\mathcal{E}_\mu^\eps(\varphi) \geq 0, \]
    \[ G_{+}(\eps) \vc = \min \left( \int \|\nabla \varphi\|^2 d\mu - \frac{4}{\eps} \mathcal{E}_\mu^\eps(\varphi), 0 \right) \]
    is $O(\eps^{1/2})$ as $\eps \to 0^+.$
    Thus
    \[ \limsup_{\eps \to 0^+} \frac{4}{\eps}\mathcal{E}_\mu^\eps(\varphi) \leq \int \|\nabla \varphi\|^2 d\mu. \]
\end{proposition}
The main purpose of this section is to prove the corresponding lower bound, under the additional regularity assumptions in Assumption \ref{assump:mu-addl-regularity}:
\begin{theorem}
\label{thm:dirichlet-form-conv}
    Under Assumption \ref{assump:mu-addl-regularity},
    \[ G_{-}(\eps) \vc = \min \left(\frac{4}{\eps} \mathcal{E}_\mu^\eps(\varphi) - \int \|\nabla \varphi\|^2 d\mu, 0 \right) \]
    is $O(\eps^{1/2})$ as $\eps \to 0^+,$ so that
    \[ \liminf_{\eps \to 0^+} \frac{4}{\eps}\mathcal{E}_\mu^\eps(\varphi) \geq \int \|\nabla \varphi\|^2 d\mu. \]
    Together with \cref{prop:limsup}, we have that for any $\eps_0 > 0$, there exists $C > 0$ such that
    \[ \left| \int \|\nabla \varphi\|^2 d\mu - \frac{4}{\eps} \mathcal{E}_\mu^\eps(\varphi) \right| \leq C\eps^{1/2} \]
    for all $\eps \in (0, \eps_0),$
    so that
    \begin{equation} 
    \label{eq:lim-dirich}
    \lim_{\eps \to 0^+} \frac{4}{\eps}\mathcal{E}_\mu^\eps(\varphi) = \int \|\nabla \varphi\|^2 d\mu. 
    \end{equation}
\end{theorem}

From the proof, we will see that the constant $C > 0$ in \cref{thm:dirichlet-form-conv} may depend on 
\[ \beta \vc = \sum_{k, l} \left\| \frac{\partial \varphi}{\partial x_k} \right\|_{C(\lomega)} \left\| \frac{\partial \varphi}{x_l} \right\|_{C(\lomega)} \int \left| \frac{\partial^2 W}{\partial x_k \partial x_l} \right|  d\mu, \]
where we recall that $W(x) = -\log \rho(x)$ for $x \in \Omega$,
in addition to the dependencies for the constant in \cref{thm:g-mu-convergence} ($\eps_0, d,$ $C_1$ and $C_2$ as in (\ref{eq:def-c-1-c-2}), $I(\mu)$, the diameter of $\supp \mu$ and the second moment of $\mu$).

We also mention that using (\ref{eq:h-eps-mu-decomp}) with \cref{thm:g-mu-convergence} and \cref{thm:dirichlet-form-conv}, we obtain a result on the behavior of $\|H^\eps_\mu[\dot{\mu}]\|_{\mathcal{H}_\mu^\eps}^2$ as $\eps \to 0^+$:
\begin{corollary}
\label{cor:h-mu-eps-norm}
    Under Assumption \ref{assump:mu-addl-regularity},
    % \[ \lim_{\eps \to 0^+} \frac{\eps}{2}\|H^\eps_\mu[\dot{\mu}]\|_{\mathcal{H}_\mu^\eps}^2 = 0. \]
    $\frac{\eps}{2}\|H^\eps_\mu[\dot{\mu}]\|_{\mathcal{H}_\mu^\eps}^2 = O(\eps^{1/2})$
    as $\eps \to 0^+.$
\end{corollary}
\begin{remark}
The conclusions of \cref{thm:dirichlet-form-conv} and \cref{cor:h-mu-eps-norm} may not hold if $\mu$ is not absolutely continuous with respect to the Lebesgue measure on $\R^d$. One can see this from results in \cite{mordant2026convergence} where $\mu$ is finitely supported. We can also see that (\ref{eq:lim-dirich}) cannot hold if $\varphi \in C_c^\infty(\R^d)$ is identically 0 on the support of $\mu$ but $\nabla \varphi$ is non-zero on a Borel set $S$ with $\mu(S) > 0$. For example, if $\mu$ is supported on a $d-1$ dimensional hyperplane $P$ in $\R^d$ and $\varphi$ is identically zero on $P$, then $\frac{4}{\eps}\mathcal{E}_\mu^\eps(\varphi) = 0$ for all $\eps > 0$, but $\langle v, \nabla \varphi\rangle$ need not be zero for $v$ orthogonal to $P$. Hence $\int \|\nabla \varphi\|^2 d\mu$ may be non-zero.
\end{remark}

% \cref{subsec:dirich-conv} will be devoted to proving \cref{thm:dirichlet-form-conv}. In \cref{subsec:abs-cont}, we show that \cref{thm:dirichlet-form-conv} and \cref{cor:h-mu-eps-norm} may not hold if $\mu$ is not absolutely continuous with respect to the Lebesgue measure on $\R^d.$

% \subsection{Lower bound on $\mathcal{E}_\mu^\eps(\varphi)$}
% \label{subsec:dirich-conv}

The approach to lower bound $\mathcal{E}_\mu^\eps(\varphi)$ is similar to \cite[Proposition 3.3]{mordant2026convergence}, wherein we showed that for $\mu$ satisfying Assumption \ref{assump:mu-addl-regularity} and a fixed non-zero $w \in \R^d$,
\[ \frac{1}{\eps}  \left(\int \left(\left( y - T_\mu^\eps(x)\right)^\top w \right)^2 d\pi_{\mu, \mu}^\eps(x, y) \right)  = \Theta(1)  \]
as $\eps \to 0^+.$ The proof strategy there was inspired by \cite{chewi2023entropic}, where the Brascamp-Lieb and Cram\'er-Rao inequalities were used to upper and lower bound covariance matrices to prove Caffarelli's contraction theorem. As we only need the lower bound here, we will only use the following variant of the Cram\'er-Rao inequality.
\begin{lemma}
\label{lemma:modified-cramer-rao}
  Assume $\mu$ satisfies the assumptions in Assumption \ref{assump:mu-addl-regularity}.
 Recall that
   \[W(x) \vc= -\log \rho(x) = - 2 \log \widetilde{\rho}(x) \] 
   for $x \in \Omega$. 
  Fix any $w \in \R^d$ and let $h(x) \vc = \langle w, x\rangle$. Then $\nabla^2W$ is integrable with respect to $\mu$, and
   \begin{equation}
   \label{eq:modified-cramer-rao}
   \|w\|^2 \leq  \left( \mathrm{Var}_\mu(h) \right)^{1/2} \left( w^\top \E_\mu[\nabla^2 W] w \right)^{1/2}, 
   \end{equation}
   where we use $\mathrm{Var}_\mu(h) \vc= \int (h(x) - \E_\mu[h])^2 d\mu(x)$ to denote the variance of $h$ with respect to $\mu$.
\end{lemma}
Although this is not the common way that Cram\'er-Rao is stated, (\ref{eq:modified-cramer-rao}) can be proven en route to proving Cram\'er-Rao; see, for example, the proof of \cite[Lemma A.1]{mordant2026convergence}. Under Assumption \ref{assump:mu-addl-regularity}, we can apply Green's identity to show
\[ \int_\Omega \frac{\partial^2 W}{\partial x_k \partial x_l} \rho(x) dx = 4 \int_\Omega \frac{\partial \widetilde{\rho}}{\partial x_l} \frac{\partial \widetilde{\rho}}{\partial x_k} dx, \]
for $\widetilde{\rho} = \sqrt{\rho}$, so $\E_\mu[\nabla^2 W]$ is the Fisher information matrix. 

In what follows, we will apply \cref{lemma:modified-cramer-rao} to the probability measure $\pi_x^\eps$ given by
\begin{equation}
\label{eq:conditional-prob}
d\pi_x^\eps(y) \vc= k_\mu^\eps(x, y) d\mu(y)
\end{equation}
for each $x \in \Omega.$
If $\mu$ satisfies Assumption \ref{assump:mu-addl-regularity}, then for any fixed $x \in \Omega,$ $\pi_x^\eps$ has density 
\begin{equation}
\label{eq:pi_x-eps-density}
y \mapsto k_\mu^\eps(x, y) \rho(y) = \exp \left( \frac{f_{\mu, \mu}^\eps(x) + f_{\mu, \mu}^\eps(y) - \|x-y\|^2}{\eps} \right) \rho(y)
\end{equation}
% Since $f_{\mu, \mu}^\eps$ is smooth (recall the representation \eqref{eq:schrodinger-1-1}), each $\pi_x^\eps$ satisfies Assumption
and, since $f_{\mu, \mu}^\eps$ is smooth by (\ref{eq:schrodinger-1-1}), satisfies Assumption \ref{assump:mu-addl-regularity} whenever $\mu$ does. Specifically, \cref{lemma:modified-cramer-rao} allows us to prove the following proposition:
\begin{proposition}
\label{prop:liminf-a-eps-squared}
Assume $\mu$ satisfies Assumption \ref{assump:mu-addl-regularity}. 
Then
\[ \frac{2}{\eps} \int \left( (y - T_\mu^\eps(x)) \cdot \nabla \varphi (x) \right)^2 d\pi_{\mu, \mu}^\eps(x, y) \geq \frac{1}{2} \left(   \sqrt{\left(\frac{\eps \beta}{2} \right)^2 + 4 \left( \int \|\nabla \varphi\|^2 d\mu\right)^2} -\frac{\eps \beta}{2} \right),\]
where
% \[ \beta \vc = \|\varphi\|_{C^1(\lomega)}^2\sum_{k, l} \int \left| \frac{\partial^2 W}{\partial x_k \partial x_l}(y) \right|  d\mu(y). \]
\[ \beta \vc = \sum_{k, l} \left\| \frac{\partial \varphi}{\partial x_k} \right\|_{C(\lomega)} \left\| \frac{\partial \varphi}{x_l} \right\|_{C(\lomega)} \int \left| \frac{\partial^2 W}{\partial x_k \partial x_l} \right|  d\mu. \]
Therefore
\[ \liminf_{\eps \to 0^+} \frac{2}{\eps} \int \left( (y - T_\mu^\eps(x)) \cdot \nabla \varphi (x) \right)^2 d\pi_{\mu, \mu}^\eps(x, y) \geq \int \|\nabla \varphi\|^2 d\mu. \]
\end{proposition}

\begin{proof}
    We recall from \cite{chewi2023entropic, daniels2021score} that we can write the Hessian of $\psi^\eps(x) \vc = \|x\|^2 - f^\eps_{\mu, \mu}(x)$ in terms of the covariance of $Y \sim \pi_x^\eps$, as defined in (\ref{eq:conditional-prob}):
\begin{equation}
\label{eq:hess-potential}
\nabla^2 \psi^\eps(x) = \frac{4}{\eps} \int (y - T_\mu^\eps(x)) (y- T_\mu^\eps(x))^\top \kk^\eps_\mu(x, y) d\mu(y) = \frac{4}{\eps} \mathrm{Cov}_{Y \sim \pi_x^\eps}(Y) 
\end{equation}
for each $x \in \Omega.$
Moreover, from (\ref{eq:pi_x-eps-density}), we can see that
\[
-\nabla^2 \log \pi_x^\eps (y) = \frac{1}{\eps} \nabla^2 \psi^\eps(y) + \nabla^2 W(y) 
\]
for $x, y \in \Omega$, where by a slight abuse of notation we identify $\pi_x^\eps$ with its density. Now fix any $x \in \Omega$.
Applying \cref{lemma:modified-cramer-rao} to $\pi_x^\eps$ with $w = \nabla \varphi(x),$ we obtain
\begin{equation}
\label{eq:apply-cr}
\|\nabla \varphi(x)\|^2 \leq \left( \mathrm{Var}_{\pi_x^\eps}(h_x) \right)^{1/2} \left( \nabla \varphi(x)^\top \E_{\pi_x^\eps}\left[ \frac{1}{\eps} \nabla^2 \psi^\eps + \nabla^2 W \right] \nabla \varphi(x) \right)^{1/2} 
\end{equation}
where $h_x(y) \vc = \langle \nabla \varphi(x), y \rangle.$ 
By (\ref{eq:hess-potential}),
\begin{equation}
\label{eq:variance-term}
\nabla \varphi(x)^\top \E_{\pi_x^\eps}\left[ \frac{1}{\eps} \nabla^2 \psi^\eps  \right] \nabla \varphi(x) = \frac{4}{\eps^2} \nabla \varphi(x)^\top  \mathrm{Cov}_{Y \sim \pi_x^\eps}(Y) \nabla \varphi(x) = \frac{4}{\eps^2} \mathrm{Var}_{\pi_x^\eps}(h_x),
\end{equation}
and we can upper bound
% \begin{align}
% \begin{split}
% \label{eq:upper-bound-beta}
% \E_{X \sim \mu} \left[ \nabla \varphi(X)^\top \E_{Y \sim \pi_x^\eps}\left[  \nabla^2 W (Y) \right] \nabla \varphi(X) \right] &\leq \|\varphi\|_{C^1(\lomega)}^2 \sum_{k, l} \int \left| \frac{\partial^2 W}{\partial x_k \partial x_l}(y) \right| k_\mu^\eps(x, y) d\mu(y) d\mu(x) \\
%  &= \|\varphi\|_{C^1(\lomega)}^2\sum_{k, l} \int \left| \frac{\partial^2 W}{\partial x_k \partial x_l}(y) \right|  d\mu(y).
% \end{split}
% \end{align}
\small
\begin{align}
\begin{split}
\label{eq:upper-bound-beta}
\E_{X \sim \mu} \left[ \nabla \varphi(X)^\top \E_{Y \sim \pi_X^\eps}\left[  \nabla^2 W (Y) \right] \nabla \varphi(X) \right] &\leq  \sum_{k, l} \left\| \frac{\partial \varphi}{\partial x_k} \right\|_{C(\lomega)} \left\| \frac{\partial \varphi}{x_l} \right\|_{C(\lomega)} \int \left| \frac{\partial^2 W}{\partial x_k \partial x_l}(y) \right| k_\mu^\eps(x, y) d\mu(y) d\mu(x) \\
 &= \sum_{k, l} \left\| \frac{\partial \varphi}{\partial x_k} \right\|_{C(\lomega)} \left\| \frac{\partial \varphi}{x_l} \right\|_{C(\lomega)} \int \left| \frac{\partial^2 W}{\partial x_k \partial x_l}(y) \right|  d\mu(y).
\end{split}
\end{align}
\normalsize
Each of the expectations (integrals) in (\ref{eq:upper-bound-beta}) is well-defined and finite since $\nabla^2 W$ is integrable with respect to $\mu$, and the interchange of integration order is justified by Tonelli's theorem.
The expression on the last line of (\ref{eq:upper-bound-beta}) is precisely $\beta$.
Integrating both sides of (\ref{eq:apply-cr}) against $\mu$, applying Cauchy-Schwarz and using (\ref{eq:variance-term}) and (\ref{eq:upper-bound-beta}), we obtain
\begin{equation}
\label{eq:ineq-after-cs}
\int \|\nabla \varphi\|^2 d\mu \leq \left( \int  \mathrm{Var}_{\pi_x^\eps}(h_x) d\mu(x)  \right)^{1/2} \left( \frac{4}{\eps^2} \int  \mathrm{Var}_{\pi_x^\eps}(h_x) d\mu(x) + \beta \right)^{1/2}. 
\end{equation}
For convenience, let us set $A_\eps \vc = \frac{2}{\eps} \int \left( (y - T_\mu^\eps(x)) \cdot \nabla \varphi (x) \right)^2 d\pi_{\mu, \mu}^\eps(x, y).$ By definition, 
\begin{align*}
\int \mathrm{Var}_{\pi_x^\eps}(h_x) d\mu(x) &= \int \int \left( (y - T_\mu^\eps(x)) \cdot \nabla \varphi (x) \right)^2 k_\mu^\eps(x, y) d\mu(y)d\mu(x) \\
&= \int \left( (y - T_\mu^\eps(x)) \cdot \nabla \varphi (x) \right)^2 d\pi_{\mu, \mu}^\eps(x, y),
\end{align*}
so that (\ref{eq:ineq-after-cs}) gives us
\[\left( \int \|\nabla \varphi\|^2 d\mu\right)^2 \leq \frac{\eps}{2}A_\eps \left( \frac{2}{\eps} A_\eps + \beta \right) = A_\eps^2 + \frac{\eps \beta}{2}A_\eps.  \]
As $A_\eps \geq 0$, we obtain
\[ A_\eps \geq \frac{1}{2} \left(   \sqrt{\left(\frac{\eps \beta}{2} \right)^2 + 4 \left( \int \|\nabla \varphi\|^2 d\mu\right)^2} -\frac{\eps \beta}{2} \right).\]
% upon which we can conclude that
% \[ \liminf_{\eps \to 0^+} A_\eps \geq \int \|\nabla \varphi\|^2 d\mu. \]
\end{proof}

\cref{thm:dirichlet-form-conv} now follows from a similar approximation argument as those in \cref{subsec:g-mu-convergence}.

\begin{proof}[Proof of \cref{thm:dirichlet-form-conv}]
    Recall from (\ref{eq:def-tilde-mu-eps}) that $\widetilde{\mu}^\eps \vc = \frac{1}{2}\pi_{\mu, \mu}^\eps$,
    so that
    \[ \frac{4}{\eps}\mathcal{E}_\mu^\eps(\varphi) = \frac{2}{\eps} \int \|\varphi(y) - \varphi(x)\|^2 d\pi_{\mu, \mu}^\eps(x, y). \]
    As in (\ref{eq:grad-varphi-a-eps}), we have
    \[\varphi(y) - \varphi(x) = a^\eps(x, y) + D_\varphi(y, x) - a^\eps(x, x)\]
    for all $x, y \in \lomega,$ where we recall that $a^\eps(x, y) = (y - T_\mu^\eps(x)) \cdot \nabla \varphi(x)$.
    As in the proof of \cref{thm:g-mu-convergence}, by Cauchy-Schwarz, \cref{lemma:old-error-bounds} and \cref{lemma:4th-power-bound},
    \[ \frac{2}{\eps} \left| \int \|\varphi(y) - \varphi(x)\|^2 d\pi_{\mu, \mu}^\eps(x, y) - \int \left( (y - T_\mu^\eps(x)) \cdot \nabla \varphi (x) \right)^2 d\pi_{\mu, \mu}^\eps(x, y) \right| = O(\eps^{1/2}) \]
    and so \cref{thm:dirichlet-form-conv} follows from \cref{prop:liminf-a-eps-squared}.
\end{proof}

\section*{Acknowledgments}
The author was supported in part by the Simons Foundation Math+X Investigator Award to Amit Singer. We thank Gilles Mordant for helpful discussions.

\bibliographystyle{abbrv}
\bibliography{paper-refs}

\end{document}